\documentclass[11pt,a4paper]{article}
\usepackage[margin=26mm,top=25mm,bottom=26mm,headheight=14pt]{geometry}
\usepackage{amsmath,amsthm,amssymb,booktabs,tikz,fancyhdr}
\usepackage[colorlinks,linkcolor=nav,citecolor=nav,urlcolor=nav]{hyperref}
\definecolor{nav}{HTML}{183955}
\definecolor{cA}{HTML}{116E9B}
\definecolor{cT1}{HTML}{B74717}
\definecolor{cT2}{HTML}{783E92}
\definecolor{cB}{HTML}{007D65}
\definecolor{gridline}{HTML}{D5E0E8}
\hypersetup{pdftitle={The eigenvalue region of standardized Laplacians of order five and its boundary realizations}}
\newtheorem{theorem}{Theorem}
\newtheorem{lemma}[theorem]{Lemma}
\newtheorem{prop}[theorem]{Proposition}
\newtheorem{cor}[theorem]{Corollary}
\theoremstyle{definition}
\newtheorem{cert}[theorem]{Certificate}
\newcommand{\R}{\mathbb R}
\newcommand{\C}{\mathbb C}
\newcommand{\Q}{\mathbb Q}
\newcommand{\one}{\mathbf 1}
\newcommand{\LL}{\Lambda_5}
\newcommand{\re}{\operatorname{Re}}
\newcommand{\im}{\operatorname{Im}}
\newcommand{\dd}{\mathrm d}
\newcommand{\disc}{\operatorname{disc}}
\newcommand{\res}{\operatorname{Res}}
\newcommand{\diag}{\operatorname{diag}}
\newcommand{\wt}{w^\circ}
\newcommand{\neig}{\mathcal N}
\newcommand{\ip}[2]{\langle #1,#2\rangle}
\newcommand{\iu}{\mathrm{i}}
\newcommand{\Z}{\mathbb Z}
\newcommand{\code}[1]{\texttt{#1}}
\allowdisplaybreaks[2]
\numberwithin{equation}{section}
\title{\bfseries The eigenvalue region of standardized\\ Laplacians of order five\\ and its boundary realizations\thanks{The work of the first author was partially supported by the Israel Science Foundation (grant 907/24).}}
\author{%
 Pavel Chebotarev\thanks{E-mail: pavel4e@gmail.com, pavel4e@technion.ac.il}\\[2pt]
 {\small Department of Mathematics}\\[-2pt]
 {\small Technion -- Israel Institute of Technology}\\[-2pt]
 {\small Haifa, Israel}
 \and
 Hariprasad Manjunath\thanks{E-mail: hariprasad.h@chanakyauniversity.edu.in}\\[2pt]
 {\small School of Mathematics and Natural Sciences}\\[-2pt]
 {\small Chanakya University}\\[-2pt]
 {\small Devanahalli, India}}
\hypersetup{pdfauthor={Pavel Chebotarev and Hariprasad Manjunath}}
\date{}
\begin{document}
\maketitle
\begin{abstract}
We determine the eigenvalue region of standardized Laplacians of order five, the smallest order for which the 2005 polygon conjecture fails. The region consists of the conjectured polygon together with four congruent caps. On each affected edge the boundary departs tangentially from a vertex and returns tangentially after a fraction $(3-\sqrt5)/2$ of the edge length. The four intervening arcs have minimal algebraic degrees $20,6,26,44$ over $\C$. We classify the matrices realizing every boundary point. At each nonreal boundary point the realization is unique up to simultaneous permutation of rows and columns. Our computer-assisted proof continues uniqueness from the return point by reducing competing realizations to low-dimensional faces of the weight cube. At the return, two stationary heights first differ at order $5/2$. They trace the two real half-branches of a cusp.
\end{abstract}
\noindent\textit{Keywords.} Directed graph, Laplacian matrix, eigenvalue region, inverse eigenvalue problem, computer-assisted proof.

\section{Introduction}
Which numbers occur as eigenvalues of a real $n\times n$ matrix $L$ whose row sums vanish and whose off-diagonal entries belong to $[-1/n,0]$? We call such a matrix a \emph{standardized Laplacian} and write $\Lambda_n$ for the set of all such numbers. The matrix $I-L$ is stochastic, with an upper bound on each off-diagonal entry. Thus the problem has the form of the classical stochastic eigenvalue problem of Dmitriev, Dynkin and Karpelevi\v c \cite{DD,K}, with an additional constraint on each row.

Agaev and Chebotarev \cite{AC} inscribed a polygon $S_n$ in $\Lambda_n$. Its vertices come from circulant matrices. The question whether the polygon exhausts the region has a sharp answer. Equality holds up to order four, with computer-assisted proofs for order four by Liu \cite{Liu} and Marshall \cite{Marshall}. The first author \cite{failure} proved strict inclusion for every $n\ge5$. Liu \cite{Liu} also proved nonconvexity in this range.

For order five, the first author \cite[Section~6, Conjecture~3]{edges} proposed a boundary consisting, over one edge, of four algebraic arcs $A,T_1,T_2,B$ followed by a line segment $E$. The conjecture specifies the realizing families, their order, the degrees $20$ and $6$ for the first two arcs and the return point predicted by the second-order analysis of \cite[Theorem~7]{edges}. The central problem is to exclude realizations beyond the proposed curve.

In earlier work \cite[Sections~4--7]{note}, the second author studied these families in the more general setting of a directed cycle with additional arcs. For order five, the resulting computer-assisted enclosure places the upper boundary within $8.9\cdot10^{-5}$ of the proposed curve and bounds the maximum outward distance by $2.565\cdot10^{-3}$ \cite[Theorem~7.3]{note}. The reduction to one fractional entry per row and the multi-affine exclusion test in that work motivate our approach. We settle the exact-curve problem of \cite[Section~9, item~2]{note} and classify \emph{all} matrices realizing each nonreal boundary point. In particular, reflection symmetry of the chord weights follows from the proof even though the twenty directed weights vary independently.

We prove the description in \cite[Conjecture~3]{edges} with a clarification about branch selection. At the return point the stationarity equations for $B$ hold along the circulant family as well. Even among noncirculant solutions, two stationary branches approach the same point from the same side of the edge. We distinguish them by a signed Fourier parameter and determine which gives the outer boundary.

\subsection{Coordinates and main result}
We index vertices by $\Z/5\Z$. Write $\one$ for the all-ones column and $\iu$ for the imaginary unit. Put
\[
 R=5L,\qquad R_{ij}=-w_{ij}\ (i\ne j),\quad 0\le w_{ij}\le1,\quad R\one=0.
\]
Let $(Qv)_i=v_{i+1}$ and define the \emph{chord face} by
\[
 \neig(w)=I-Q+\diag(w)(I-Q^2),\qquad w=(w_0,\ldots,w_4)\in[0,1]^5.
\]
On this face $w_i=w_{i,i+2}$, with indices taken modulo five. The five arcs $i\to i+1$ have weight one. We use
\[
 \mu=e^{-2\pi\iu/5},\quad g=1-\mu^2,\quad
 \rho=\frac{\sqrt5-1}{2},\qquad \tau=1-\rho=\rho^2.
\]
The polygon $S_5$ is the convex hull of the points $\lambda_j=\sum_{k=1}^j(1-\mu^k)/5$ for $0\le j\le4$ and their conjugates. In particular $\lambda_0=0$, $\re\lambda_2=1/2$, and $\lambda_4=1$. Use orthogonal coordinates
\begin{equation}\label{eq:coord}
 \lambda_e(t)=\lambda_1+tg/5,\qquad
 \lambda(t,d)=\lambda_e(t)+\iu(g/|g|)d,\qquad u=1-5\lambda.
\end{equation}
Thus $t$ measures progress along the edge from $\lambda_1$ to $\lambda_2$ as a fraction of its length and $d$ is signed Euclidean distance from its line, positive outwards. For $0\le t\le1$ let $D(t)=\max\{d:\lambda(t,d)\in\LL\}$. The maximum exists by compactness and $\lambda_e(t)\in\sigma(\neig(t\one)/5)$. Set $q_1=\lambda_e(\tau)$.
We call the closed region between the edge and the graph of $D$ for $0\le t\le\tau$ the \emph{upper left cap}.

\begin{theorem}[Boundary and rigidity]\label{th:main}
The graph $\Gamma=\{\lambda(t,D(t)):0\le t\le1\}$ consists, in order, of the four arcs $A,T_1,T_2,B$ specified in Section~\ref{sec:path} and the segment $E=\{\lambda_e(t):\tau\le t\le1\}$. We have $D(t)>0$ for $0<t<\tau$ and $D(0)=0$ and $D(t)=0$ for $\tau\le t\le1$.
For each point of $\Gamma$ there is a distinguished chord vector $\wt=(s,a,b,b,a)$, with the following constraints.
\begin{center}
\begin{tabular}{@{}llll@{}}
\toprule
Piece & Chord weights & Parameter in order of traversal & Final event\\
\midrule
$A$ & $(s,a,0,0,a)$ & $s$ increases from 0 & $s=1$\\
$T_1$ & $(1,a,0,0,a)$ & $a$ increases & the two zero chords begin to grow\\
$T_2$ & $(1,a,b,b,a)$ & $b$ increases from 0 & the weight $s$ begins to fall\\
$B$ & $(s,a,b,b,a)$ & first mode decreases & $s=a=b=\tau$\\
$E$ & $t\one$ & $t$ increases from $\tau$ & $t=1$\\
\bottomrule
\end{tabular}
\end{center}
For every standardized Laplacian $L$ of order five,
\begin{equation}\label{eq:rig}
 \lambda(t,D(t))\in\sigma(L)
 \quad\Longleftrightarrow\quad
 5L=\Pi^T\neig(\wt)\Pi\quad\text{for some permutation matrix }\Pi .
\end{equation}
The indicated eigenvalue is simple. The entire region is the union of $S_5$ and the four images of
\[
 \{\lambda(t,d):0\le t\le\tau,\ 0\le d\le D(t)\}
\]
under the group generated by conjugation and $z\mapsto1-\bar z$.
\end{theorem}

In the notation of \cite[Conjecture~4.1]{note}, the relevant family is $\neig(w)=N_1(w)$. Thus the theorem establishes the proposed reduction for the cap with $(n,m)=(5,1)$. It also shows that \emph{every} realization on its outer boundary belongs to this family up to relabeling. Corollary~\ref{cor:all} extends the uniqueness statement to the rest of the nonreal boundary. The same corollary characterizes the realizations at $0$ and $1$.

\begin{figure}[ht]
\centering
\begin{tikzpicture}[>=stealth,font=\small]
\begin{scope}[x=31cm,y=1.24cm]
\foreach \i in {0,1,2} {\draw[gridline] (0,\i)--(.422,\i);
\node[left] at (0,\i) {$\i$};}
\foreach \i in {0.1,0.2,0.3} {
\draw[gridline] (\i,0)--(\i,2.68);
\node[below] at (\i,0) {$\i$};}
\draw[->,nav] (0,0)--(.435,0) node[right] {$t$};
\draw[->,nav] (0,0)--(0,2.84) node[right] {$10^3 D(t)$};
\draw[line width=1.25pt,cA] plot coordinates {(0.00000000,0.00000000) (0.00409040,0.00150846) (0.00818080,0.00601322) (0.01227120,0.01348107) (0.01636160,0.02387566) (0.02045200,0.03715742) (0.02454239,0.05328346) (0.02863279,0.07220749) (0.03272319,0.09387969) (0.03681359,0.11824670) (0.04090399,0.14525146) (0.04499439,0.17483318) (0.04908479,0.20692727) (0.05317519,0.24146523) (0.05726559,0.27837463) (0.06135599,0.31757904) (0.06544638,0.35899799) (0.06953678,0.40254691) (0.07362718,0.44813713) (0.07771758,0.49567581) (0.08180798,0.54506599) (0.08589838,0.59620650) (0.08998878,0.64899205) (0.09407918,0.70331318) (0.09816958,0.75905634) (0.10225998,0.81610386) (0.10635037,0.87433406) (0.11044077,0.93362129) (0.11453117,0.99383597) (0.11862157,1.05484473) (0.12271197,1.11651045) (0.12680237,1.17869240) (0.13089277,1.24124636) (0.13498317,1.30402472) (0.13907357,1.36687665) (0.14316397,1.42964827) (0.14725437,1.49218276) (0.15134476,1.55432057) (0.15543516,1.61589963) (0.15952556,1.67675548) (0.16361596,1.73672154) (0.16770636,1.79562927) (0.17179676,1.85330843) (0.17588716,1.90958729) (0.17997756,1.96429284) (0.18406796,2.01725107) (0.18815836,2.06828719) (0.19224875,2.11722586) (0.19633915,2.16389149) (0.20042955,2.20810842) (0.20451995,2.24970122) (0.20861035,2.28849494) (0.21270075,2.32431531) (0.21679115,2.35698906) (0.22088155,2.38634409) (0.22497195,2.41220977) (0.22906235,2.43441714) (0.23315274,2.45279915) (0.23724314,2.46719088) (0.24133354,2.47742977) (0.24542394,2.48335581) (0.24951434,2.48481176) (0.25360474,2.48164332) (0.25769514,2.47369936) (0.26178554,2.46083203) (0.26587594,2.44289698) (0.26996634,2.41975348) (0.27405673,2.39126461) (0.27814713,2.35729734) (0.28223753,2.31772268) (0.28632793,2.27241583) (0.29041833,2.22125623) (0.29450873,2.16412769) (0.29859913,2.10091845) (0.30268953,2.03152130) (0.30677993,1.95583360) (0.31087033,1.87375736) (0.31496073,1.78519929) (0.31905112,1.69007085) (0.32314152,1.58828825) (0.32723192,1.47977252)};
\draw[line width=1.25pt,cT1] plot coordinates {(0.32723192,1.47977252) (0.32759251,1.46984487) (0.32795310,1.45979252) (0.32831370,1.44961554) (0.32867429,1.43931404) (0.32903488,1.42888811) (0.32939547,1.41833784) (0.32975606,1.40766332) (0.33011665,1.39686466) (0.33047724,1.38594194) (0.33083783,1.37489525) (0.33119843,1.36372468) (0.33155902,1.35243033) (0.33191961,1.34101229) (0.33228020,1.32947065) (0.33264079,1.31780549) (0.33300138,1.30601691) (0.33336197,1.29410500) (0.33372256,1.28206984) (0.33408315,1.26991153) (0.33444375,1.25763015) (0.33480434,1.24522579) (0.33516493,1.23269854) (0.33552552,1.22004848) (0.33588611,1.20727570) (0.33624670,1.19438030) (0.33660729,1.18136234) (0.33696788,1.16822193) (0.33732848,1.15495914)};
\draw[line width=1.25pt,cT2] plot coordinates {(0.33732848,1.15495914) (0.33819165,1.12313771) (0.33905482,1.09146231) (0.33991799,1.05993294) (0.34078116,1.02854958) (0.34164434,0.99731221) (0.34250751,0.96622083) (0.34337068,0.93527541) (0.34423385,0.90447592) (0.34509702,0.87382235) (0.34596020,0.84331467) (0.34682337,0.81295285) (0.34768654,0.78273687) (0.34854971,0.75266669) (0.34941288,0.72274227) (0.35027606,0.69296359) (0.35113923,0.66333060) (0.35200240,0.63384327) (0.35286557,0.60450155) (0.35372874,0.57530541) (0.35459192,0.54625478) (0.35545509,0.51734964) (0.35631826,0.48858992) (0.35718143,0.45997557) (0.35804460,0.43150655) (0.35890778,0.40318279) (0.35977095,0.37500423) (0.36063412,0.34697083) (0.36149729,0.31908250)};
\draw[line width=1.25pt,cB] plot coordinates {(0.36149729,0.31908250) (0.36247664,0.28832756) (0.36345491,0.25921074) (0.36443116,0.23174836) (0.36540432,0.20595251) (0.36637325,0.18183065) (0.36733668,0.15938500) (0.36829319,0.13861209) (0.36924126,0.11950215) (0.37017917,0.10203858) (0.37110505,0.08619738) (0.37201684,0.07194656) (0.37291227,0.05924570) (0.37378884,0.04804539) (0.37464379,0.03828688) (0.37547410,0.02990176) (0.37627644,0.02281184) (0.37704716,0.01692915) (0.37778225,0.01215625) (0.37847730,0.00838686) (0.37912748,0.00550679) (0.37972749,0.00339551) (0.38027157,0.00192814) (0.38075338,0.00097828) (0.38116606,0.00042158) (0.38150211,0.00014033) (0.38175341,0.00002916) (0.38191120,0.00000192) (0.38196601,0.00000000)};
\draw[nav,line width=1.1pt] (.381966,0)--(.424,0);
\foreach \x/\y in {.32723192/1.47977252,.33732848/1.15495914,.36149729/.31908250,.38196601/0}
\fill[nav] (\x,\y) circle(1.4pt);
\draw[gridline,dashed] (.248777335,0)--(.248777335,2.48488653);
\fill[cA] (.248777335,2.48488653) circle(1.9pt);
\node[nav,below] at (.248777335,0) {$t_{\max}$};
\node[nav,below] at (.381966011,0) {$\tau$};
\node[cA] at (.16,2.20) {$A$};
\node[cT1] at (.350,1.55) {$T_1$};
\node[cT2] at (.372,.98) {$T_2$};
\node[cB] at (.384,.39) {$B$};
\node[nav] at (.415,.19) {$E$};
\end{scope}
\end{tikzpicture}
\caption{The cap in edge coordinates. The blue dot marks the maximum. The dark dots mark changes in the active constraints. Only the initial part of $E$ is shown.}\label{fig:cap}
\end{figure}
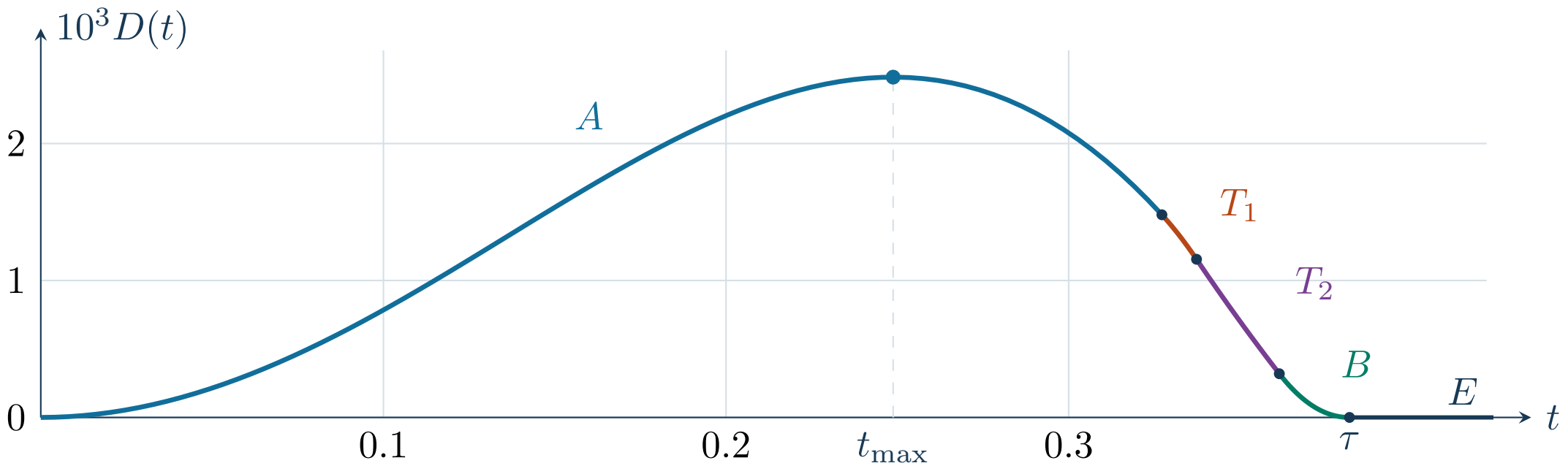

\begin{theorem}[Geometry]\label{th:geom}
In the Cartesian coordinates of $\lambda$ the four arcs lie on absolutely irreducible curves defined over $\Q$ of degrees $20,6,26,44$, respectively. These degrees are minimal even over $\C$. The function $D$ is continuously differentiable on $[0,1]$ and its second derivative jumps at all four joins. Let $t_{12}$ be the parameter at the join of $T_1$ and $T_2$. On $A$ there is a unique inflection, at $t=t_0$ with $0.1369551<t_0<0.1369555$. The height $D$ is
\begin{enumerate}
\renewcommand{\labelenumi}{\textup{(\roman{enumi})}}
\setlength{\itemsep}{0pt}\setlength{\parskip}{0pt}
\item strictly convex on $[0,t_0]$ (the initial part of $A$),
\item strictly concave on $[t_0,t_{12}]$ (the rest of $A$ and all of $T_1$),
\item strictly convex on $[t_{12},\tau]$ ($T_2$ and $B$).
\end{enumerate}
\noindent The zeros of $D'$ are $0$, a single point $t_{\max}$ in $(0,\tau)$, and all of $[\tau,1]$.

The greatest distance of a point of $\LL$ from $S_5$ is attained at four symmetry-related points. On the upper left cap the maximizer satisfies
\[
 \begin{aligned}
 |t_{\max}-0.248777335014186252|&<5\cdot10^{-19},\\
 |D(t_{\max})-0.002484886525712766|&<5\cdot10^{-19}.
 \end{aligned}
\]
At the return, with $\delta=\tau-t\downarrow0$ and $C=(5+\sqrt5)/20$,
\begin{equation}\label{eq:return}
 \frac{D(t)}{C}=\frac{5+4\sqrt5}{8}\delta^2+
 \sqrt{\frac{495+209\sqrt5}{128}}\,\delta^{5/2}+O(\delta^3).
\end{equation}
The underlying algebraic curves of $A$ at $\lambda_1$ and of $B$ at $q_1$ have local real analytic equations $y^2=x^4$ and $y^2=x^5$, respectively, in suitable coordinates.
\end{theorem}

\begin{figure}[ht]
\centering
\begin{tikzpicture}[>=stealth,font=\small]
\begin{scope}[scale=6]
\fill[nav!5] (0,0)--(.1381966,.1902113)--(.5,.30776835)--(.8618034,.1902113)--(1,0)--(.8618034,-.1902113)--(.5,-.30776835)--(.1381966,-.1902113)--cycle;
\draw[nav!45] (-.05,0)--(1.05,0);
\foreach \f in {-1,1}{
\begin{scope}[yscale=\f]
\foreach \m in {-1,1}{
\begin{scope}[shift={(.5,0)},xscale=\m]
\begin{scope}[shift={(-.5,0)}]
\draw[nav,semithick] (0,0)--(.1381966,.1902113);
\draw[nav,semithick] (.27639320,.2351141)--(.5,.30776835);
\draw[cT1,line width=.95pt] plot coordinates {(0.13819660,0.19021130) (0.13967606,0.19069359) (0.14115458,0.19117873) (0.14263220,0.19166669) (0.14410891,0.19215743) (0.14558472,0.19265092) (0.14705966,0.19314711) (0.14853373,0.19364596) (0.15000695,0.19414743) (0.15147934,0.19465146) (0.15295092,0.19515800) (0.15442170,0.19566699) (0.15589170,0.19617837) (0.15736095,0.19669207) (0.15882946,0.19720803) (0.16029727,0.19772617) (0.16176439,0.19824641) (0.16323085,0.19876869) (0.16469668,0.19929290) (0.16616191,0.19981897) (0.16762657,0.20034680) (0.16909069,0.20087629) (0.17055430,0.20140735) (0.17201743,0.20193986) (0.17348013,0.20247374) (0.17494242,0.20300885) (0.17640434,0.20354508) (0.17786594,0.20408232) (0.17932726,0.20462044) (0.18078832,0.20515932) (0.18224919,0.20569883) (0.18370989,0.20623882) (0.18517048,0.20677917) (0.18663101,0.20731973) (0.18809150,0.20786036) (0.18955203,0.20840091) (0.19101262,0.20894124) (0.19247334,0.20948119) (0.19393423,0.21002061) (0.19539535,0.21055935) (0.19685674,0.21109723) (0.19831845,0.21163411) (0.19978055,0.21216982) (0.20124308,0.21270420) (0.20270609,0.21323709) (0.20416965,0.21376831) (0.20563380,0.21429770) (0.20709859,0.21482510) (0.20856409,0.21535034) (0.21003035,0.21587325) (0.21149742,0.21639366) (0.21296535,0.21691141) (0.21443420,0.21742633) (0.21590403,0.21793826) (0.21737488,0.21844703) (0.21884680,0.21895249) (0.22031986,0.21945447) (0.22179410,0.21995280) (0.22326957,0.22044735) (0.22474633,0.22093794) (0.22622442,0.22142443) (0.22770389,0.22190667) (0.22918479,0.22238451) (0.23066716,0.22285781) (0.23215106,0.22332643) (0.23363652,0.22379023) (0.23512360,0.22424907) (0.23661232,0.22470283) (0.23810273,0.22515138) (0.23959488,0.22559460) (0.24108880,0.22603237) (0.24258453,0.22646457) (0.24408211,0.22689109) (0.24558156,0.22731183) (0.24708293,0.22772668) (0.24858624,0.22813556) (0.25009152,0.22853835) (0.25159881,0.22893498) (0.25310812,0.22932536) (0.25461949,0.22970942) (0.25613295,0.23008707) (0.25613295,0.23008707) (0.25626648,0.23012002) (0.25640005,0.23015285) (0.25653366,0.23018556) (0.25666730,0.23021815) (0.25680099,0.23025063) (0.25693471,0.23028298) (0.25706847,0.23031522) (0.25720227,0.23034734) (0.25733611,0.23037934) (0.25746999,0.23041123) (0.25760390,0.23044299) (0.25773786,0.23047464) (0.25787185,0.23050617) (0.25800588,0.23053759) (0.25813995,0.23056888) (0.25827405,0.23060006) (0.25840819,0.23063112) (0.25854238,0.23066206) (0.25867660,0.23069289) (0.25881086,0.23072360) (0.25894515,0.23075419) (0.25907949,0.23078467) (0.25921386,0.23081503) (0.25934827,0.23084527) (0.25948272,0.23087540) (0.25961720,0.23090541) (0.25975172,0.23093530) (0.25988629,0.23096508) (0.25988629,0.23096508) (0.26020842,0.23103628) (0.26053051,0.23110763) (0.26085255,0.23117912) (0.26117454,0.23125074) (0.26149650,0.23132250) (0.26181840,0.23139441) (0.26214026,0.23146645) (0.26246208,0.23153863) (0.26278385,0.23161095) (0.26310558,0.23168340) (0.26342726,0.23175600) (0.26374889,0.23182873) (0.26407048,0.23190161) (0.26439203,0.23197462) (0.26471353,0.23204777) (0.26503499,0.23212106) (0.26535640,0.23219449) (0.26567776,0.23226805) (0.26599908,0.23234176) (0.26632036,0.23241560) (0.26664159,0.23248958) (0.26696278,0.23256370) (0.26728392,0.23263796) (0.26760501,0.23271236) (0.26792607,0.23278689) (0.26824707,0.23286157) (0.26856803,0.23293638) (0.26888895,0.23301132) (0.26888895,0.23301132) (0.26925278,0.23309720) (0.26961572,0.23318451) (0.26997742,0.23327316) (0.27033748,0.23336303) (0.27069550,0.23345399) (0.27105101,0.23354590) (0.27140350,0.23363859) (0.27175242,0.23373187) (0.27209715,0.23382552) (0.27243703,0.23391930) (0.27277133,0.23401293) (0.27309922,0.23410612) (0.27341983,0.23419851) (0.27373217,0.23428974) (0.27403517,0.23437937) (0.27432765,0.23446695) (0.27460831,0.23455196) (0.27487575,0.23463383) (0.27512838,0.23471195) (0.27536451,0.23478565) (0.27558225,0.23485418) (0.27577955,0.23491674) (0.27595417,0.23497248) (0.27610365,0.23502046) (0.27622532,0.23505970) (0.27631627,0.23508914) (0.27637337,0.23510766) (0.27639320,0.23511410)};
\end{scope}
\end{scope}}
\end{scope}}
\foreach \x/\y in {0/0,.1381966/.1902113,.5/.30776835,.8618034/.1902113,1/0,.2763932/.2351141}
\fill[nav] (\x,\y) circle(.115mm);
\node[left] at (-.01,0) {$0$};
\node[right] at (1.01,0) {$1$};
\node[above left] at (.1381966,.1902113) {$\lambda_1$};
\node[above] at (.5,.30776835) {$\lambda_2$};
\node[above right] at (.8618034,.1902113) {$\lambda_3$};
\node[above] at (.2763932,.2351141) {$q_1$};
\node[nav] at (.5,.1) {$S_5$};
\end{scope}
\begin{scope}[shift={(10.0,0)},scale=1.5]
\foreach \i in {0,...,4}
\node[circle,fill=white,draw=nav,inner sep=1.8pt] (v\i) at ({90-72*\i}:1.15) {$\i$};
\foreach \i/\k in {0/1,1/2,2/3,3/4,4/0} \draw[->,nav,thick] (v\i)--(v\k);
\foreach \i/\k in {1/3,4/1} \draw[->,cA,thick] (v\i)--(v\k);
\foreach \i/\k in {2/4,3/0} \draw[->,cB,thick,dashed] (v\i)--(v\k);
\draw[->,cT1,very thick] (v0)--(v2);
\node[fill=white,inner sep=1pt,text=cT1] at (.118,.785) {$s$};
\node[fill=white,inner sep=1pt,text=cA] at (-.72,.355) {$a$};
\node[fill=white,inner sep=1pt,text=cA] at (-.39,-.72) {$a$};
\node[fill=white,inner sep=1pt,text=cB] at (-.13,.74) {$b$};
\node[fill=white,inner sep=1pt,text=cB] at (.42,-.74) {$b$};
\end{scope}
\end{tikzpicture}
\caption{Left, $\Lambda_5$ at equal scales on both axes. At this scale the four curved parts are visible mainly through their color. Right, the distinguished realization on the upper left cap. The outer cycle has unit weights in $5L$. The chord of weight $s$ is saturated on $T_1$ and $T_2$, and the dashed chords first acquire positive weight on $T_2$.}\label{fig:matrix}
\end{figure}
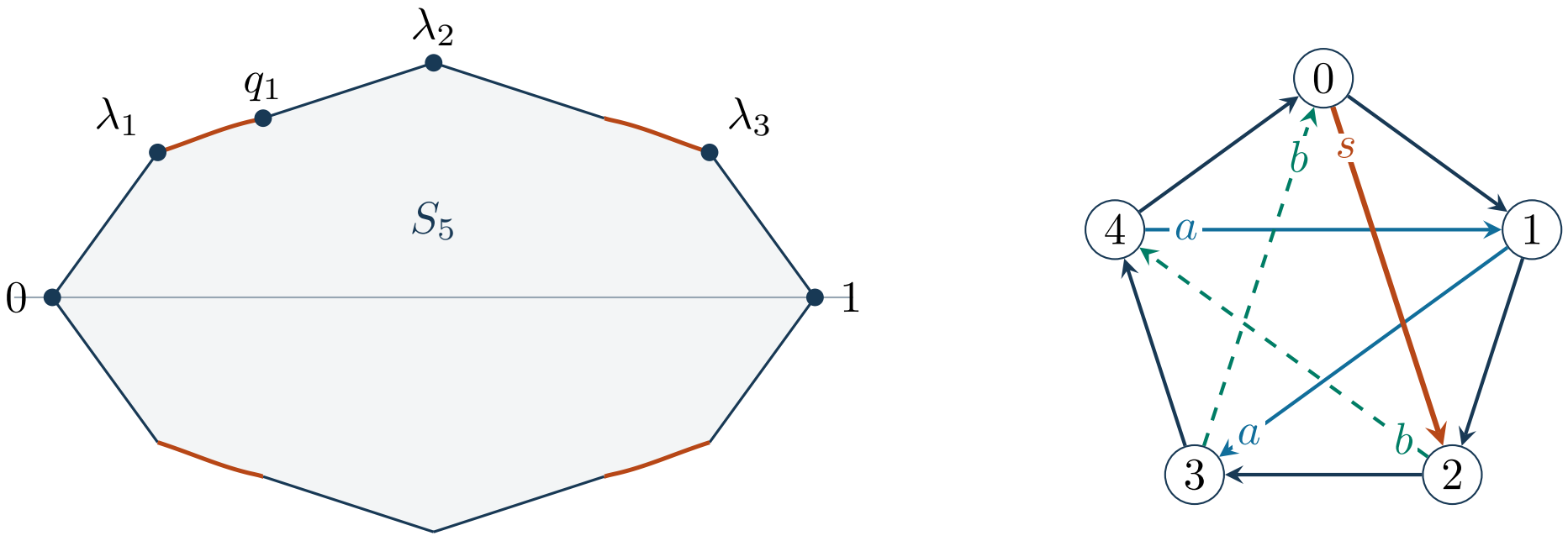

\subsection{Strategy of the proof}
We first construct an attainable path without assuming that it lies on the boundary. We then ask whether any point of this path has a second realization up to relabeling. The set of parameters admitting such a competitor is relatively closed by compactness and uniform local isolation. To prove openness, we minimize the number of fractional weights in a competing realization. These are weights of $R=5L$ strictly between zero and one.

At a fixed spectral point we regard the real and imaginary parts of the determinant as two equations in the weights. If their differential in the fractional weights has rank two, the implicit function theorem continues the competitor. At smaller rank, row affinity leaves at most one fractional weight per row. A finite cover either rules out a competitor of this kind or gives an attainable point higher on the same normal. In the latter case the triangle lemma supplies competitors at all nearby parameters. Uniqueness at $q_1$ thus propagates along the curved part up to, but excluding, $\lambda_1$. A sector bound handles $\lambda_1$ separately.

Section~\ref{sec:continuation} gives the continuation argument. On $E$ we check two types of faces without restricting the rank. On the curved part we need only the first type at rank at most one. Sections~\ref{sec:E}--\ref{sec:A} establish the local comparisons, and Section~\ref{sec:global} completes the global exclusion. Sections~\ref{sec:algebra} and~\ref{sec:geometry} treat the algebraic curves and their geometry. The electronic supplement~\cite{supplement} contains the programs, input polynomials and logs. Appendix~\ref{sec:intervals} describes the arithmetic and the checks.

Generative AI played a substantial role in the discovery and development of the proofs. The \hyperref[sec:disclosure]{disclosure at the end of the paper} describes the division of work.

\section{The distinguished path}\label{sec:path}
We first construct a path of attainable points without assuming its extremality. For $z_1,z_2\in\C$ write $[z_1,z_2]=\im(\bar z_1 z_2)$ and $\ip{z_1}{z_2}=\re(\bar z_1 z_2)$. Passing to the quotient by the constants gives the monic quartic
\begin{equation}\label{eq:quotient}
 P(u;R)=\frac{\det((u-1)I+R)}{u-1}=\det(uI_4+K),\qquad
 K_{ij}=R_{ij}-R_{4j}-\delta_{ij}\quad(i,j<4).
\end{equation}
On the chord face put $P(u;w)=P(u;\neig(w))$. Write $e_j(w)$ for the elementary symmetric functions. With $e_j=e_j(w)$ and $J_w=\sum_i w_iw_{i+1}$, expansion gives
\begin{equation}\label{eq:quartic}
 P=u^4+(1+e_1)u^3+(1+e_1+e_2)u^2+(1+e_1+e_3+J_w)u+1+J_w+e_4 .
\end{equation}
In particular $P$ is unchanged by reversing the order of the five weights, a special case of \cite[Lemma~6]{edges}. Cyclically shifting the vector $(a,s,a,b,b)$ used in \cite[Section~6]{edges} and \cite[Section~5]{note} puts the middle chord at position zero. Put
\[
 \Psi(u,a,b,s)=P(u;(s,a,b,b,a)),\qquad
 \chi_a=\Psi_a/2,\quad \chi_b=\Psi_b/2,\quad \chi_s=\Psi_s .
\]
Subscripts on $\Psi$ denote partial derivatives. By reflection, at $w=(s,a,b,b,a)$ the individual chord derivatives satisfy
\[
 (P_{w_0},P_{w_1},P_{w_2},P_{w_3},P_{w_4})
   =(\chi_s,\chi_a,\chi_b,\chi_b,\chi_a).
\]
Thus varying $a$ changes two chords, whereas varying $s$ changes only one. Put
\[
 \ell=[\chi_a,\chi_s],\qquad \nu=2[\chi_b,\chi_a].
\]
For the normal component $[P,\chi_a]$, the switching quantities $\ell,\nu$ are the linear coefficients of a decrease of $s$ and a simultaneous increase of the two weights $b$.

In \cite[Theorem~6.1]{note} the second author derived a switching law at proximal boundary points without a simplicity hypothesis. Here we use the simple-root form of \cite[Theorem~1]{edges} to locate switches on a candidate curve. At a simple root, $\partial\lambda/\partial w_j=P_{w_j}/(5P_u)$. The direction of variation in $a$ is therefore parallel to $\chi_a/P_u$. Whenever this is a nonzero tangent, the normal component of the eigenvalue variation in $w_j$ vanishes precisely when $[P_{w_j},\chi_a]=0$. In particular, $\ell=0$ and $\nu=0$ give the two switching tests used below. We use stationarity to construct candidates and establish extremality separately.

\subsection{The first three pieces}
Write $\zeta_s=u+s$, $\zeta=\zeta_1=u+1$ and $D_0=u^2+\zeta$. With $b=0$ we have
\[
 B_0=D_0+ua,\quad \Omega=(u+2a)D_0+ua^2,\quad
 \Psi=\zeta_s\Omega+\zeta,\quad \chi_s=\Omega,\quad \chi_a=\zeta_s B_0.
\]
On $A$ solve the two complex equations in $u\in\C$ and $a,\varkappa\in\R$
\begin{equation}\label{eq:A}
 \zeta_s\Omega+\zeta=0,\qquad \Omega=\varkappa\chi_a,\qquad
 (u,a,\varkappa)|_{s=0}=(\mu,0,1),\qquad 0\le s\le1 .
\end{equation}
Here and below a real analytic continuation is taken from the specified solution. At $s=1$ we have $\Omega=-1$ and $\ell=\im \chi_a=0$.
For $T_1$ set $s=1,b=0$. Then $\Psi=\zeta \mathcal C_a(u)$, where
\[
 \mathcal C_a(z)=z^3+(1+2a)z^2+(1+a)^2z+1+2a.
\]
This is the $T_1$ stratum of \cite[Section~5.2]{note}. In the coordinate $u=1-5\lambda$ the full factorization is $(u+1)\mathcal C_a(u)$. Only the cubic contributes to the nonreal arc.
Use the two real coordinates
\[
 X=2\re u,\qquad Y=|u|^2 .
\]
Comparing coefficients in $\mathcal C_a(z)=(z+m)(z^2-Xz+Y)$ gives
\begin{equation}\label{eq:cubic}
 m=\frac{4Y-1}{Y+2\sqrt{Y(Y-2)^2+Y-1}},\quad
 a=\frac{mY-1}2,\quad X=(1-Y)m,\quad u=\frac X2-\iu\sqrt{Y-X^2/4}.
\end{equation}
The two ends $Y_{\mathrm{L}},Y_{\mathrm{R}}$ are the respective zeros of $\ell,\nu$. They are the unique roots of
\begin{align*}
 p_{\mathrm{L}}(Y)&=Y^5-12Y^4+39Y^3-63Y^2+53Y-17,\\
 p_7(Y)&=Y^7-Y^6-7Y^5+23Y^4+8Y^3-83Y^2+71Y-13
\end{align*}
in $(1.40227419,1.40227420)$ and $(1.42328083,1.42328084)$, respectively. Indeed, on the cubic,
\[
 \chi_a=(1-a)u^2+(1-a-a^2)u-2a,\quad
 \chi_b=u^2+au+a^2-a-1,\quad \chi_s=-1 .
\]
Dividing $\ell$ and $\nu/2$ by $\im u$ gives, respectively, $\ell_{\rm red}=(1-a)X+1-a-a^2$ and
$\nu_{\rm red}=(-Y+a^2-a-1)\ell_{\rm red}-(X+a)(-(1-a)Y-2a)$.
The resultants in $m$ of $(Y-2)^2m^2+2Ym+1-4Y$ with $4\ell_{\rm red},16\nu_{\rm red}$ are $16(Y-2)p_{\mathrm{L}}$ and $256(Y-2)(Y^2+1)p_{\mathrm{R}}$, where
\[
 p_{\mathrm{R}}(Y)=(Y^2-4Y+5)p_7(Y).
\]
The supplement uses the degree-nine polynomial $p_{\mathrm{R}}$. Since $Y^2-4Y+5=(Y-2)^2+1>0$, it has the same real roots and signs as $p_7$.

On $T_2$ take $s=1$ and solve
\begin{equation}\label{eq:T}
 \Psi=0,\qquad [\chi_a,\chi_b]=0,\qquad \ell=[\chi_a,\chi_s]
\end{equation}
for $u,a,\ell$ as functions of $b$, starting at the right end of $T_1$. Stop at the first zero $b_*$ of $\ell$. Thus the two constraints that distinguish $T_1$ from $B$ are removed in succession.

\subsection{Fourier coordinates and the return branch}\label{sec:fourier}
To avoid a singular system at the circulant, construct $B$ in reverse. For real weights write
\[
 w_i=M+2\re(Z\mu^i+W\mu^{2i}),\qquad
 r_1=|Z|,\quad r_2=|W|,\quad p=r_1^2+r_2^2 ,
\]
where $M$ is the mean and $Z,W$ are the first two Fourier coefficients. Define
\[
 T=\re(Z^2\bar W+W^2Z),\quad V=\re(Z^3W+W^3\bar Z),\quad
 K_0=r_1^4+r_2^4-r_1^2r_2^2-2V .
\]
For $w-M\one$, $e_2=-5p$, $e_3=10T$, $e_4=5K_0$. For the original weights, $J_w=5(M^2+\rho r_1^2-(1+\rho)r_2^2)$. Consequently, with $\Phi=P/5$,
\begin{align}
 H_0&=u^2+3Mu+3M^2,\quad D_1=u+2M,\quad
 B_1=-H_0+\rho \zeta,\quad C_1=-H_0-(1+\rho)\zeta,\notag\\
 \Phi_0&=(u^4+u^3+u^2+u+1)/5+(u^3+u^2+u)M
 +(2u^2+\zeta)M^2+2uM^3+M^4,\notag\\
 \Phi&=\Phi_0+B_1r_1^2+C_1r_2^2+2D_1T+K_0 .\label{eq:fourier}
\end{align}
For the distinguished vector take $Z=h$, $W=k=h^2q$, both real. Then
\begin{equation}\label{eq:weightsB}
 s=M+2h+2k,\quad a=M+\rho h-(1+\rho)k,\quad b=M-(1+\rho)h+\rho k.
\end{equation}
Denote the restriction of $\Phi$ to real $h,k$ by $\phi$. Differentiate before imposing $k=h^2q$. The following quotients extend polynomially to $h=0$:
\begin{align*}
 N=\phi_M&=\partial_M\Phi_0-3D_1(h^2+k^2)+4hk(h+k),\\
 U=\phi_h/(2h)&=B_1+D_1(2k+khq)+2h^2-k^2-3hk-k^2hq,\\
 V_1=\phi_k/(2h^2)&=C_1q+D_1(1+2hq)+2k^2q-k-h-3hkq.
\end{align*}
We solve
\begin{equation}\label{eq:B}
 \phi=0,\quad [U,N]=[V_1,N]=0,\qquad
 (u,M,q)|_{h=0}=(\mu-\tau g,\tau,(28-4\rho)/55)
\end{equation}
up to the first $h_*$ with $s=1$. At $h=0$, $B_1=-N$ and the last equation reduces to $(7-6\rho)q=4-4\rho$. For $h>0$, \eqref{eq:B} expresses collinearity of all three weight derivatives. In the forward direction we follow $h$ from $h_*$ to zero and then take $E$.

The unregularized collinearity equations also hold for every circulant $w=t\one$, since all five individual chord derivatives coincide there. Connectedness alone therefore cannot specify the desired branch through $q_1$. Equation~\eqref{eq:B} with $h>0$ fixes the choice. Section~\ref{sec:ends} compares the two signs of $h$.

\begin{cert}[Continuation]\label{cert:path}
The following enclosures use the method in Appendix~\ref{sec:intervals}. A prime denotes differentiation with respect to the indicated parameter.
\begin{enumerate}
\item On $A$, $t'(s),a'(s),\varkappa,1-a,-\im u,\ip{P_ug}{\chi_a}$ are positive. At $s=1$, $1.4022741925<Y<1.4022741927$.
\item On $1435/1024\le Y\le1458/1024$, \eqref{eq:cubic} gives $0.47<a<0.52$. With subscripts here denoting derivatives along $T_1$, the quantities $a_Y$, $t_a$, $\ell_a$, $-\nu_a$, $-\re \chi_a$ and $\ip{P_ug}{\chi_a}$ are positive. The signs of $(\ell,\nu)$ change from $(-,+)$ to $(+,-)$, with zeros in the intervals above.
\item On $0\le b\le38/1024$, \eqref{eq:T} continues from $u$ near $-0.29943144-1.15482538\iu$ and $a$ near $0.50683753$. We have $0.50<a<0.53$, $(\re u)',(\im u)',\ell',\re \chi_a<0$, $\ip{P_ug}{\chi_a}>0$ and $0.036188873<b_*<0.036188875$.
\item On $0\le h\le259/1024$, \eqref{eq:B} gives $0<a,b<1$, $q>0$, $hq<1$, $s'>0$, $N\ne0$ and $\re(g\phi_u/N)>1/2$. We have $0.252390824<h_*<0.252390826$. On the retained part, $-0.383<\re u<-0.343$ and $-1.177<\im u<-1.163$.
\end{enumerate}
\end{cert}
These bounds give simplicity since $P_u\ne0$. On $T_2$, $t'=-\ip{u'}{g}/|g|^2>0$ because both components of $u'$ are negative. The coordinate bounds on $B$ give $0<t<1$ and $\im\lambda>0$, which suffice here. We prove injectivity on $B$ in Section~\ref{sec:complete}. Section~\ref{sec:geometry} gives a separate differential test for strict monotonicity and convexity.

\noindent At $s=1$ on $A$ we have $\ell=0$. At $b=0$ on $T_2$ we have $\nu=0$ and $1.42328083<Y<1.42328084$. Both endpoints satisfy $\mathcal C_a(u)=0$. Since $u$ is nonreal, the remaining root is $-m$ with $m=(1+2a)/Y>0$. In both isolating intervals the quadratic for $m$ has positive leading coefficient and negative constant term. Hence its unique positive root is the one in \eqref{eq:cubic}. The resultant identities and the isolated roots of $p_{\mathrm{L}},p_7$ now identify the first two joins, including the weights.

\paragraph{An exact test for the third join.}
Let $\boldsymbol\psi=(\psi_0,\psi_1)$ and $\mathbf v=(v_0,v_1)$ be the coefficient vectors in the basis $1,z$ of the remainders of $\Psi(z,a,b,1)$ and $\Psi_s(z,a,b,1)$ modulo $z^2-Xz+Y$, respectively. Both ends in question solve
\begin{equation}\label{eq:join}
 \boldsymbol\psi=0,\qquad \det(\boldsymbol\psi_a,\boldsymbol\psi_b)=\det(\boldsymbol\psi_a,\mathbf v)=0 .
\end{equation}
Indeed, evaluation at $z=u$ for nonreal $u$ is a real-linear isomorphism of the remainder space. The two programs \code{t2.cpp} and \code{proof.cpp} separately check, by integer comparison of interval endpoints, that their respective solutions lie within $10^{-7}$ in the maximum norm in $(a,b,X,Y)$ of
\[
 c=(0.5185943767280719,0.03618887353903289,2x_0,x_0^2+y_0^2),
\]
where $x_0=-0.3444447402188103$ and $y_0=-1.165056620597214$.
For the map $f$ in \eqref{eq:join}, let $J=f'(c)^{-1}$ at this rational center. On the box $\|z\|_\infty\le10^{-6}$, \code{join\_rational.py} checks by exact rational arithmetic that
\[
 \sup_z\|I-Jf'(c+z)\|_\infty<6.52\cdot10^{-5},
 \qquad \|Jf(c)\|_\infty<4.44\cdot10^{-16}.
\]
Indeed, expand $z-Jf(c+z)$ about zero. A nonconstant monomial $c_\alpha z^\alpha$ contributes at most $|c_\alpha|\,|\alpha|\,r^{|\alpha|-1}$ to its Jacobian row sum on a box of radius $r$. Summing these bounds gives the first inequality, and the constant terms give the second.
Thus $z\mapsto z-Jf(c+z)$ is a contraction into the same box. Its unique fixed point gives the unique zero of $f$ in the box centered at $c$. This identifies the two ends without a rounding convention for the transition point.

\begin{table}[ht]
\centering\small
\caption{The three interior switches and the return. Entries are rounded for orientation. The equations determine the points.}\label{tab:ends}
\begin{tabular}{@{}lrrrr@{}}
\toprule
Join & $t$ & $d$ & $a$ & $b$\\
\midrule
$A,T_1$ & 0.3272319223 & 0.0014797725 & 0.4783598571 & 0\\
$T_1,T_2$ & 0.3373284753 & 0.0011549591 & 0.5068375257 & 0\\
$T_2,B$ & 0.3614972917 & 0.0003190825 & 0.5185943767 & 0.0361888735\\
$B,E$ & 0.3819660113 & 0 & 0.3819660113 & 0.3819660113\\
\bottomrule
\end{tabular}
\end{table}

\begin{figure}[htbp]
\centering
\begin{tikzpicture}[>=stealth,
 vertex/.style={circle,inner sep=0pt,minimum size=3.85mm,fill=nav,
 text=white,font=\sffamily\bfseries\scriptsize},
 chord/.style={->,line width=.98pt,preaction={draw=white,line width=2.3pt,-}},
 lab/.style={inner sep=.65pt,fill=white,font=\small},
 base/.style={->,line width=.8pt,draw=nav}]
\definecolor{ws}{HTML}{B6401B}
\definecolor{wa}{HTML}{2159AC}
\definecolor{wb}{HTML}{007469}
\definecolor{we}{HTML}{704096}
\foreach \stage/\name/\weights in
 {0/A/{s,a,0,0,a},1/T_1/{1,a,0,0,a},2/T_2/{1,a,b,b,a},
  3/B/{s,a,b,b,a},4/E/{t,t,t,t,t}}{
 \begin{scope}[shift={({2.78*\stage+1.39},3.94)}]
 \node[font=\normalsize] at (0,1.73) {$\name$};
 \foreach \i in {0,...,4}
    \node[vertex] (v\i) at ({90-72*\i}:1.18) {\i};
 \foreach \i/\j in {0/1,1/2,2/3,3/4,4/0}
    \draw[base] (v\i)--(v\j);
 \ifnum\stage=4
  \foreach \i/\j in {0/2,1/3,2/4,3/0,4/1}
   \draw[chord,we] (v\i)--(v\j);
  \foreach \i/\j in {0/2,1/3,2/4,3/0,4/1}
   \path (v\i)--node[lab,text=we] {$t$} (v\j);
 \else
  \draw[chord,ws] (v0)--(v2);
  \foreach \i/\j in {1/3,4/1}
   \draw[chord,wa] (v\i)--(v\j);
  \ifnum\stage>1
   \foreach \i/\j in {2/4,3/0}
    \draw[chord,wb] (v\i)--(v\j);
   \foreach \i/\j in {2/4,3/0}
    \path (v\i)--node[lab,text=wb] {$b$} (v\j);
  \fi
  \foreach \i/\j in {1/3,4/1}
   \path (v\i)--node[lab,text=wa] {$a$} (v\j);
  \path (v0)--node[lab,text=ws] {$\ifcase\stage s\or 1\or 1\or s\fi$} (v2);
 \fi
 \node[font=\small] at (0,-1.48) {$(\weights)$};
 \end{scope}
}
\foreach \i in {1,2,3,4} \draw[gridline] (2.78*\i,2.25)--(2.78*\i,5.47);
\begin{scope}[x=2.78cm,y=1.89cm]
 \foreach \i in {1,3} \fill[gridline!30] (\i,0) rectangle ++(1,1);
 \foreach \v/\lab in {0/0,0.5/{1/2},1/1}
  \draw[gridline] (0,\v) node[left,nav,font=\scriptsize] {$\lab$} -- (5,\v);
 \foreach \i/\lab in {0/0,1/0.32723,2/0.33733,3/0.36150,4/\tau,5/1}
  \draw[gridline] (\i,1.04)--(\i,-.04) node[below,nav,font=\footnotesize] {$\lab$};
 \foreach \i/\lab in {0/\lambda_1,4/q_1,5/\lambda_2}
    \node[below,nav,font=\footnotesize] at (\i,-.28) {$\lab$};
 \node[nav,font=\footnotesize] at (2.5,-.34) {edge parameter $t$};
 \node[nav,rotate=90,font=\scriptsize] at (-.43,.5) {weight in $5L$};
 \draw[line width=1pt,ws] plot coordinates {
  (0.0000000,0.0000000) (0.0250000,0.0205437) (0.0500000,0.0412760) (0.0750000,0.0622043) (0.1000000,0.0833363) (0.1250000,0.1046796) (0.1500000,0.1262416) (0.1750000,0.1480296) (0.2000000,0.1700506) (0.2250000,0.1923115) (0.2500000,0.2148186) (0.2750000,0.2375778) (0.3000000,0.2605945) (0.3250000,0.2838735) (0.3500000,0.3074189) (0.3750000,0.3312338) (0.4000000,0.3553205) (0.4250000,0.3796804) (0.4500000,0.4043138) (0.4750000,0.4292197) (0.5000000,0.4543960) (0.5250000,0.4798394) (0.5500000,0.5055450) (0.5750000,0.5315069) (0.6000000,0.5577175) (0.6250000,0.5841680) (0.6500000,0.6108482) (0.6750000,0.6377466) (0.7000000,0.6648501) (0.7250000,0.6921447) (0.7500000,0.7196152) (0.7750000,0.7472450) (0.8000000,0.7750170) (0.8250000,0.8029127) (0.8500000,0.8309134) (0.8750000,0.8589994) (0.9000000,0.8871507) (0.9250000,0.9153470) (0.9500000,0.9435677) (0.9750000,0.9717922) (1.0000000,1.0000000)};
 \fill[ws] (1,1.0000000) circle[radius=1.5pt];
 \draw[line width=1pt,wa,dashed] plot coordinates {
  (0.0000000,0.0000000) (0.0250000,0.0102395) (0.0500000,0.0205082) (0.0750000,0.0308097) (0.1000000,0.0411477) (0.1250000,0.0515262) (0.1500000,0.0619495) (0.1750000,0.0724217) (0.2000000,0.0829475) (0.2250000,0.0935317) (0.2500000,0.1041792) (0.2750000,0.1148950) (0.3000000,0.1256846) (0.3250000,0.1365533) (0.3500000,0.1475066) (0.3750000,0.1585503) (0.4000000,0.1696900) (0.4250000,0.1809316) (0.4500000,0.1922808) (0.4750000,0.2037435) (0.5000000,0.2153253) (0.5250000,0.2270320) (0.5500000,0.2388688) (0.5750000,0.2508412) (0.6000000,0.2629543) (0.6250000,0.2752126) (0.6500000,0.2876207) (0.6750000,0.3001826) (0.7000000,0.3129019) (0.7250000,0.3257817) (0.7500000,0.3388245) (0.7750000,0.3520325) (0.8000000,0.3654070) (0.8250000,0.3789488) (0.8500000,0.3926583) (0.8750000,0.4065348) (0.9000000,0.4205772) (0.9250000,0.4347837) (0.9500000,0.4491518) (0.9750000,0.4636785) (1.0000000,0.4783599)};
 \fill[wa] (1,0.4783599) circle[radius=1.5pt];
 \draw[line width=1pt,wb,densely dotted] plot coordinates {
  (0.0000000,0.0000000) (1.0000000,0.0000000)};
 \fill[wb] (1,0.0000000) circle[radius=1.5pt];
 \draw[line width=1pt,ws] plot coordinates {
  (1.0000000,1.0000000) (2.0000000,1.0000000)};
 \fill[ws] (2,1.0000000) circle[radius=1.5pt];
 \draw[line width=1pt,wa,dashed] plot coordinates {
  (1.0000000,0.4783599) (1.0624162,0.4801397) (1.1248435,0.4819196) (1.1872820,0.4836994) (1.2497316,0.4854793) (1.3121924,0.4872591) (1.3746643,0.4890390) (1.4371474,0.4908188) (1.4996417,0.4925987) (1.5621472,0.4943785) (1.6246638,0.4961584) (1.6871917,0.4979383) (1.7497309,0.4997181) (1.8122813,0.5014980) (1.8748429,0.5032778) (1.9374158,0.5050577) (2.0000000,0.5068375)};
 \fill[wa] (2,0.5068375) circle[radius=1.5pt];
 \draw[line width=1pt,wb,densely dotted] plot coordinates {
  (1.0000000,0.0000000) (2.0000000,0.0000000)};
 \fill[wb] (2,0.0000000) circle[radius=1.5pt];
 \draw[line width=1pt,ws] plot coordinates {
  (2.0000000,1.0000000) (3.0000000,1.0000000)};
 \fill[ws] (3,1.0000000) circle[radius=1.5pt];
 \draw[line width=1pt,wa,dashed] plot coordinates {
  (2.0000000,0.5068375) (2.0623256,0.5075560) (2.1246753,0.5082766) (2.1870489,0.5089994) (2.2494463,0.5097244) (2.3118673,0.5104515) (2.3743117,0.5111808) (2.4367792,0.5119123) (2.4992698,0.5126460) (2.5617832,0.5133818) (2.6243192,0.5141199) (2.6868777,0.5148601) (2.7494585,0.5156025) (2.8120613,0.5163472) (2.8746859,0.5170940) (2.9373322,0.5178431) (3.0000000,0.5185944)};
 \fill[wa] (3,0.5185944) circle[radius=1.5pt];
 \draw[line width=1pt,wb,densely dotted] plot coordinates {
  (2.0000000,0.0000000) (2.0623256,0.0022618) (2.1246753,0.0045236) (2.1870489,0.0067854) (2.2494463,0.0090472) (2.3118673,0.0113090) (2.3743117,0.0135708) (2.4367792,0.0158326) (2.4992698,0.0180944) (2.5617832,0.0203562) (2.6243192,0.0226180) (2.6868777,0.0248799) (2.7494585,0.0271417) (2.8120613,0.0294035) (2.8746859,0.0316653) (2.9373322,0.0339271) (3.0000000,0.0361889)};
 \fill[wb] (3,0.0361889) circle[radius=1.5pt];
 \draw[line width=1pt,ws] plot coordinates {
  (3.0000000,1.0000000) (3.0334959,0.9845492) (3.0669725,0.9690983) (3.1004144,0.9536475) (3.1338055,0.9381966) (3.1671282,0.9227458) (3.2003638,0.9072949) (3.2334924,0.8918441) (3.2664926,0.8763932) (3.2993413,0.8609424) (3.3320141,0.8454915) (3.3644847,0.8300407) (3.3967250,0.8145898) (3.4287050,0.7991390) (3.4603925,0.7836881) (3.4917531,0.7682373) (3.5227501,0.7527864) (3.5533440,0.7373356) (3.5834929,0.7218847) (3.6131517,0.7064339) (3.6422724,0.6909830) (3.6708036,0.6755322) (3.6986903,0.6600813) (3.7258738,0.6446305) (3.7522916,0.6291796) (3.7778766,0.6137288) (3.8025574,0.5982779) (3.8262578,0.5828271) (3.8488966,0.5673762) (3.8703871,0.5519254) (3.8906371,0.5364745) (3.9095485,0.5210237) (3.9270167,0.5055728) (3.9429309,0.4901220) (3.9571733,0.4746711) (3.9696190,0.4592203) (3.9801358,0.4437694) (3.9885839,0.4283186) (3.9948157,0.4128677) (3.9986756,0.3974169) (4.0000000,0.3819660)};
 \fill[ws] (4,0.3819660) circle[radius=1.5pt];
 \draw[line width=1pt,wa,dashed] plot coordinates {
  (3.0000000,0.5185944) (3.0334959,0.5162626) (3.0669725,0.5138873) (3.1004144,0.5114675) (3.1338055,0.5090023) (3.1671282,0.5064909) (3.2003638,0.5039323) (3.2334924,0.5013257) (3.2664926,0.4986700) (3.2993413,0.4959643) (3.3320141,0.4932077) (3.3644847,0.4903992) (3.3967250,0.4875378) (3.4287050,0.4846226) (3.4603925,0.4816525) (3.4917531,0.4786266) (3.5227501,0.4755439) (3.5533440,0.4724034) (3.5834929,0.4692040) (3.6131517,0.4659447) (3.6422724,0.4626247) (3.6708036,0.4592427) (3.6986903,0.4557980) (3.7258738,0.4522894) (3.7522916,0.4487160) (3.7778766,0.4450768) (3.8025574,0.4413708) (3.8262578,0.4375972) (3.8488966,0.4337548) (3.8703871,0.4298429) (3.8906371,0.4258604) (3.9095485,0.4218065) (3.9270167,0.4176803) (3.9429309,0.4134809) (3.9571733,0.4092075) (3.9696190,0.4048592) (3.9801358,0.4004352) (3.9885839,0.3959347) (3.9948157,0.3913568) (3.9986756,0.3867009) (4.0000000,0.3819660)};
 \fill[wa] (4,0.3819660) circle[radius=1.5pt];
 \draw[line width=1pt,wb,densely dotted] plot coordinates {
  (3.0000000,0.0361889) (3.0334959,0.0420265) (3.0669725,0.0479660) (3.1004144,0.0540102) (3.1338055,0.0601616) (3.1671282,0.0664231) (3.2003638,0.0727976) (3.2334924,0.0792879) (3.2664926,0.0858971) (3.2993413,0.0926283) (3.3320141,0.0994847) (3.3644847,0.1064695) (3.3967250,0.1135861) (3.4287050,0.1208380) (3.4603925,0.1282287) (3.4917531,0.1357617) (3.5227501,0.1434408) (3.5533440,0.1512697) (3.5834929,0.1592522) (3.6131517,0.1673923) (3.6422724,0.1756938) (3.6708036,0.1841609) (3.6986903,0.1927977) (3.7258738,0.2016082) (3.7522916,0.2105967) (3.7778766,0.2197674) (3.8025574,0.2291244) (3.8262578,0.2386720) (3.8488966,0.2484145) (3.8703871,0.2583560) (3.8906371,0.2685007) (3.9095485,0.2788527) (3.9270167,0.2894160) (3.9429309,0.3001946) (3.9571733,0.3111922) (3.9696190,0.3224124) (3.9801358,0.3338587) (3.9885839,0.3455344) (3.9948157,0.3574424) (3.9986756,0.3695855) (4.0000000,0.3819660)};
 \fill[wb] (4,0.3819660) circle[radius=1.5pt];
 \draw[line width=1pt,we] plot coordinates {
  (4.0000000,0.3819660) (5.0000000,1.0000000)};
 \fill[we] (5,1.0000000) circle[radius=1.5pt];
 \fill[we] (4,.381966) circle[radius=1.7pt];
 \foreach \x/\y/\lab/\col in {1.5/.82/s/ws,1.5/.64/a/wa,1.5/.14/b/wb,4.11/.25/\tau/we,4.58/.56/t/we}
    \node[\col,font=\small] at (\x,\y) {$\lab$};
\end{scope}
\end{tikzpicture}
\caption{The realizing digraphs from $\lambda_1$ to $\lambda_2$.
The outer cycle has unit weights in $5L$ throughout. The diagrams show the
interiors of the five pieces. The solid, dashed and dotted curves
give $s,a,b$, respectively. At $q_1$ they meet at
$\tau=(3-\sqrt5)/2$ and continue as a single curve on $E$.
Each piece has its own linear scale in $t$. The three decimal labels
are rounded switching values of $t$.}
\label{fig:chord-path}
\end{figure}
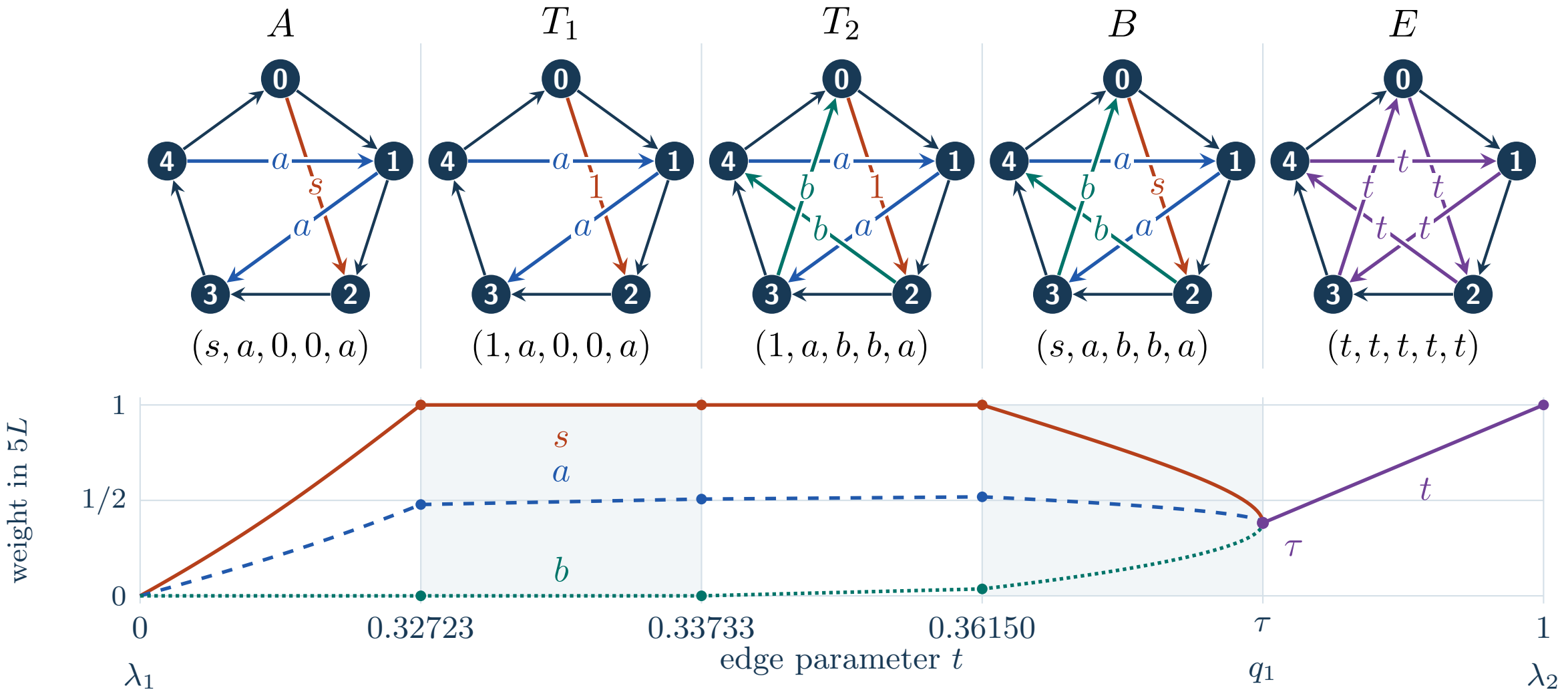

Figure~\ref{fig:chord-path} shows how the realizing digraph changes.
Three chords appear on leaving $\lambda_1$ and the other two on entering
$T_2$. On entering $B$ the chord of weight one begins to lose weight,
while the set of arcs stays fixed. At $q_1$ cyclic symmetry returns.

\section{Continuing uniqueness}\label{sec:continuation}
Call the permutation copies of the distinguished realization \emph{standard} at the current parameter. This definition uses the parameter, so it does not presuppose that the spectral path is simple. The \emph{rank} of a realization is the real rank of the differential of $(\re P,\im P)$ with respect to those weights strictly between 0 and 1, with $u$ fixed. Such weights will be called fractional.

\begin{lemma}[A triangle of realizations]\label{lem:triangle}
If $\xi\in\LL$ is nonreal, every point strictly inside the triangle with vertices $0,1,\xi$ has a realization with all twenty weights fractional.
\end{lemma}
\begin{proof}
Write the point as $\theta\xi+(1-\theta)c$, $0<\theta,c<1$. If $\xi\in\sigma(L)$, use
\[
 \theta L+(1-\theta)c(I-\one\one^T/5).
\]
The matrix in parentheses acts as the identity on the quotient by the constants.
\end{proof}

\paragraph{An interior criterion.}
For any order $n$ and any nonreal $z$, we have $z\in\operatorname{int}\Lambda_n$ if and only if some realizing matrix has all off-diagonal entries strictly between $-1/n$ and zero. Indeed, for an interior point take $\xi=1/2+(1+\epsilon)(z-1/2)$ with $\epsilon>0$ small and apply the same triangle argument in order $n$. Conversely, given such a matrix $L$, the matrices $(1+\alpha)L+\beta(I-\one\one^T/n)$ remain admissible for small real $\alpha,\beta$. On the quotient they realize $(1+\alpha)z+\beta$, which ranges over a neighborhood of $z$ because $1,z$ are linearly independent over $\R$.

The normal to the edge at $\lambda_e(t)$ meets the real axis at
$c(t)=\re\lambda_e(t)+\im\lambda_e(t)\im g/\re g$, which lies in $(0,1)$ for $0\le t\le1$ by linearity. Hence any attainable point strictly above a path point on its normal gives nonstandard realizations for an entire neighborhood of the path point.

\paragraph{Reduction of competitors.}
In the proof of \cite[Theorem~6.3]{note} the second author minimizes the number of fractional entries among realizations of a proximal boundary point, that is, a point nearest to some exterior point. This gives a realization with at most one fractional entry per row and extends to arbitrary boundary points by compactness. Here we do not yet know that the prescribed point is on the boundary. We minimize only over competitors, keeping the isolated standard realizations out of the reduction. A free position on a face may take either endpoint of $[0,1]$, even though a fractional weight must be in $(0,1)$.

\begin{lemma}[Reduction at a fixed parameter]\label{lem:faces}
Suppose each standard realization is isolated among all realizations of the specified point. If another realization exists, one exists on a face of either of the following types.
\begin{itemize}
\item Type I has one free position per row and all other positions binary.
\item Type II has two free positions in a single row and all other positions binary.
\end{itemize}
Moreover, if a nonstandard realization minimizing the number of fractional weights has rank at most one, it belongs to a face of type I.
\end{lemma}
\begin{proof}
Choose such a minimizer of the number of fractional weights, initially without a rank restriction. The determinant is jointly affine in any one row. A real dependence among the derivative columns of its fractional entries gives a line of solutions up to the first binary endpoint. Isolation prevents this path from ending at a standard realization, contrary to minimality. This proves the last assertion and leaves at most two fractional entries per row.

If a row contains two, say $x,y$, and another row contains $v$, the equations read $\mathsf M(v)(x,y)^T=\mathbf b(v)$ with affine entries and $\mathsf M$ initially invertible. Increase $v$ toward 1, solving by Cramer's rule until an endpoint or a singular system is reached. Bounded rational functions have one-sided limits there. If all three weights remain fractional, move along the kernel in the singular row. Again a continuous path reaches a solution with fewer fractional weights, a contradiction.
\end{proof}

\begin{prop}[Continuation principle]\label{prop:cont}
Consider the parameter interval obtained by joining $A,T_1,T_2,B$ in order, omitting $\lambda_1$ but including $q_1$. The following conditions imply rigidity throughout this interval.
\begin{enumerate}
\item At $q_1$ every realization is standard.
\item Standard realizations are locally isolated uniformly in the parameter. More precisely, if parameters converge to a point of the interval and the corresponding matrices converge to a standard realization there, the matrices are eventually standard at their own parameters.
\item Every type I realization of rank at most one is standard or admits an attainable point strictly higher on the same normal.
\end{enumerate}
\end{prop}
\begin{proof}
Let $\mathcal S$ consist of parameters admitting a nonstandard realization. Compactness of the weight cube and the second condition give relative closedness. At any parameter in $\mathcal S$, minimize the number of fractional weights among nonstandard realizations. At rank two the implicit function theorem allows two fractional entries to vary with the prescribed spectral point. The solutions remain nonstandard because the finite list of standard matrices varies continuously. At smaller rank Lemma~\ref{lem:faces} and the third condition give a point $\xi$ strictly higher on the same normal. Keep $\xi$ fixed. The path point is strictly inside the triangle with vertices $0,1,\xi$, since its imaginary part is positive and its normal meets $(0,1)$. By continuity this holds for all nearby parameters. Lemma~\ref{lem:triangle} gives realizations with all weights fractional, whereas every standard matrix has unit cycle weights. Both alternatives give relative openness. The first condition and connectedness now imply $\mathcal S=\varnothing$.
\end{proof}
It suffices to check isolation on each closed side of a join since the lists agree there. Only the straight segment will require the type II test in this proof. The supplementary programs retain several additional checks at single parameters.

\subsection{The common isolation argument}\label{sec:isolate}
We repeatedly choose two real components $F,G$ of the equation $P=0$, allowing multiplication by a smooth nonvanishing factor. Let $x$ be a free chord variable and $\eta_i\ge0$ deviations of binary weights into the cube. If
\[
 F_x\ne0,\quad G_x=0,\quad G_{\eta_i}>0
\]
at the distinguished solution, eliminate $x$ from $F=0$. The derivatives of the reduced $G$ with respect to $\eta_i$ are unchanged at the solution and stay positive nearby. If on $\eta=0$ the reduced $G$ is nonnegative with equality only at standard solutions, integration along the segment from $0$ to $\eta$, with the other independent variables held fixed and $x$ determined by $F=0$, proves isolation. This also proves the sequential assertion in Proposition~\ref{prop:cont}. In applying this argument, we verify that the comparison on $\eta=0$ holds even if the eliminated variable momentarily takes the weights outside their permitted ranges.
On $E$ the comparison holds throughout a neighborhood in the unrestricted chord coordinates. On $B$ there is strict slack in the variance bound. On $T_1,T_2$ eliminating the deviation of $a$ preserves the restrictions on the other pair. On $A$ both side weights are interior for $s>0$. At the first join the exceptional comparison of Section~\ref{sec:row} retains both inward variables of row zero.

For a step $j=1,3,4$ in row $i$, the inward derivative of $(u-1)P$ is a determinant with row $i$ replaced by $\pm(\mathbf e_i-\mathbf e_{i+j})^T$, where $\mathbf e_i$ are the coordinate vectors. The sign is negative for step 1 and positive otherwise. The routines \code{inward} test the indicated normal signs by this formula with interval entries.

\section{The straight segment as an initial set}\label{sec:E}
On $E$ take $u=\mu-tg$, $M=t$ in \eqref{eq:fourier}, and let
\[
 N_E=\partial_M\Phi_0=u^3+(1+4t)u^2+(1+2t+6t^2)u+2t+4t^3 .
\]
Write $w_i=t+m+2\re(Z\mu^i+W\mu^{2i})$ and let
$(c_1,c_2,c_3,c_4,c_5)=(2H_0+\zeta,B_1,C_1,D_1,1)/N_E$,
evaluated at $M=t$. With $x_*=r_1^2$,
\begin{align}
 \Phi/N_E={}&m+c_1 m^2+c_2 x_*+c_3 r_2^2+c_4 (2m^3-3mp+2T)\notag\\
 &+c_5 (m^4-3m^2p+4mT+K_0).\label{eq:tube}
\end{align}
In this section put $z_{\rm r}=\re z$, $z_{\rm n}=-\im z/\sin(2\pi/5)$ and write $F,G$ for these two components of $\Phi/N_E$, respectively.

\begin{cert}[A uniform neighborhood of the circulant]\label{cert:tube}
For $\tau\le t\le1$, $N_E\ne0$. If $|w_i-t|\le1/10$ for all $i$ and $F=0$, then
\[
 G\ge0.075(r_1^2+r_2)^2,
\]
with $F=G=0$ only for $w=t\one$.
\end{cert}
\begin{proof}
Here and in the following certificates we give the inequalities and the finite verification used to establish them. Parseval gives $m^2+2p\le0.01$, so $r_1,r_2\le0.071$. Put $\mathfrak r =x_*+r_2$, and for $\mathfrak r >0$ let
\[
 x=x_*/\mathfrak r ,\quad y=1-x=r_2/\mathfrak r ,\quad n=m/\mathfrak r ,\quad \widehat p=p/\mathfrak r =x+r_2y .
\]
Then $\mathfrak r \le0.076$, $\mathfrak r x\le0.005$. Write $\widehat T =T/\mathfrak r ^2$, $\widehat V =V/\mathfrak r ^2$ and $\widehat K =x^2+r_2^2y^2-r_2xy-2\widehat V $. The bounds $|\widehat T |\le xy+0.071y^2$ and $|\widehat V |\le0.071(xy+0.071y^2)$ give interval bounds for these variables. We have
\begin{align*}
 n&=-\frac{c_{2,\rm r}x+c_{3,\rm r}r_2y+c_{4,\rm r}(-3m\widehat p+2\mathfrak r \widehat T )
 +c_{5,\rm r}(-3m^2\widehat p+4m\mathfrak r \widehat T +\mathfrak r \widehat K )}
 {1+c_{1,\rm r}m+2c_{4,\rm r}m^2+c_{5,\rm r}m^3},\\
 G/\mathfrak r ^2&=(c_{1,\rm n}+2c_{4,\rm n}m+c_{5,\rm n}m^2)n^2+c_{2,\rm n}x/\mathfrak r +c_{3,\rm n}y^2\\
 &\hspace{12mm}+c_{4,\rm n}(-3n\widehat p+2\widehat T )+c_{5,\rm n}(-3mn\widehat p+4m\widehat T +\widehat K ).
\end{align*}
In \code{segment/tube.py}, split $(t-\tau)/(1-\tau)$ into 64 equal intervals and $x$ into 128. After multiplication by $\overline{N_E}$, use degree-six Bernstein coefficients for each numerator and the common denominator $2|N_E|^2$. All denominator coefficients are positive, so the ratios of corresponding coefficients bound the quotients. A rational bracket of width $10^{-20}$ for $\rho$ is verified by $\rho^2+\rho=1$.

Use $\mathfrak r_{\max}=\min(0.076,0.005/\inf x)$, omitting division at zero. Intersect $m\in[-0.1,0.1]$ four times with $\mathfrak r n$ from the first formula. Its denominator is positive even on the original interval, which also disposes of $\mathfrak r =0$. The term $c_{2,\rm n}x/\mathfrak r$ is bounded below using $c_{2,\rm n}\ge0$ and $\mathfrak r_{\max}$. With outward rounding on a grid of step $10^{-10}$ the smallest lower bound on the 8192 rectangles is $0.0755135485$.
\end{proof}

The circulant is normal and its specified eigenvalue is simple, since otherwise the determinant derivative in $m$ would vanish. At the circulant $F_m=1$, $G_m=0$, and the derivative of $P/(5N_E)$ in one weight of step $j$ is $(1-\mu^j)/(5g)$ by the Fourier eigenvectors. This gives positive inward derivatives of $G$ on all fifteen nonchord positions. Section~\ref{sec:isolate} applies even at $t=1$, since the certificate only requires proximity to $t$.

\subsection{A second neighborhood at the binary endpoint}\label{sec:binary}
For the finite cover one more quantitative estimate is needed. Suppose that $t$ and the five chord weights belong to $[0.995,1]$ and the sum $v$ of deviations of the other weights from their prescribed binary values is at most $0.005$. Decompose
\[
 R=\neig(t\one)+\Delta_c+\Delta_o,\quad \Delta_c=\diag(w-t\one)(I-Q^2),\quad
 \|\Delta_c\|\le0.01,\quad \|\Delta_o\|\le\sqrt2v .
\]
Use Euclidean and induced operator norms. Let $f=(\mu^j)_j/\sqrt5$, $P_\perp=I-ff^*$ and let $S$ be the inverse of $\neig(t\one)-5\lambda_e(t)I$ on $f^\perp$, extended by zero. The Fourier gap at $t=1$ is $2\sin(\pi/5)>1.17$ and decreases by at most $0.02$. Thus $\|S\|<1$. The inverse $\widetilde S$ of the perturbed compression satisfies $\|\widetilde S\|<1.018$, $\|\widetilde S-S\|<0.018$ by the Neumann series. The Schur complement must satisfy
\[
 0=\{f^*(\Delta_c+\Delta_o)f-f^*(\Delta_c+\Delta_o)\widetilde S(\Delta_c+\Delta_o)f\}/g .
\]
The imaginary part of the first term is at most $-0.36v/5$. Further,
\[
 \im(-f^*\Delta_c S\Delta_c f/g)=-\sin(2\pi/5)(c_{2,\rm n}r_1^2+c_{3,\rm n}r_2^2)\le-0.95\cdot0.35p.
\]
Indeed the mean drops out of this product. At zero mean the normalized Schur complement has no linear term in $\Delta_c$ and agrees to second order with \eqref{eq:tube}, since both normalizations have mean derivative one. The final Bernstein interval gives $c_{2,\rm n}>0.38$, $c_{3,\rm n}>1.23$.
The mean part vanishes after projection on either side, and $\|I-Q^2\|=|g|$. Parseval gives $2p\le 0.005^2$ since $|w_i-t|\le0.005$. Using $\|P_\perp \Delta_c f\|,\|f^*\Delta_c P_\perp\|\le |g|\sqrt{2p}$ and $v\le0.005$, the remaining error is at most
\[
 2p|g|\cdot0.018+4\cdot1.018\sqrt p\,v+2\cdot1.018v^2/|g|
 \le0.072p+0.026v.
\]
Thus $p=v=0$, and the Schur complement gives $m=0$. The face check in Section~\ref{sec:global} completes the proof for $E$.

\section{The returning arc. A comparison on the entire chord face}\label{sec:B}
The difficulty at $q_1$ is the loss of the quadratic penalty in the first Fourier mode. We compare squared first amplitudes, ordinary second amplitudes, and two nonnegative losses caused by the phases. This yields a single test all the way to the circulant.
After elimination of the mean shift, the normal component will be a quadratic form in $r_1^2-h^2$ and $r_2-k$ plus two terms proportional to the phase losses. Their equality conditions will leave exactly five cyclic shifts for $h>0$.

Fix $h\in[0,h_*]$ and the solution of \eqref{eq:B}. For a competitor let the mean be $M+m$ and the Fourier coefficients $Z,W$ have moduli $r_1,r_2$ as in Section~\ref{sec:fourier}. Set $F-\iu G=\Phi/N$, with $N$ fixed at the distinguished solution. Here $G=-\im(\Phi/N)$. The scaling by $\sin(2\pi/5)$ is confined to Section~\ref{sec:E}.

\begin{cert}[Phase and amplitude comparison]\label{cert:B}
Under
\begin{equation}\label{eq:variance}
 |m|\le1,\qquad 0\le r_1,r_2\le3/8,\qquad 2p\le(M+m)(1-M-m)
\end{equation}
we have $F=0\Longrightarrow G\ge0$, with equality only at cyclic shifts of the distinguished weights.

For $h>0$, restrict to positive real modes $Z=r_1$, $W=r_2$. At the distinguished point the Hessian of $G$ restricted to $F=0$ is positive definite in the two amplitude variables after elimination of $m$.
\end{cert}
\begin{proof}
Define
\begin{align*}
 T_*&=r_1r_2(r_1+r_2),& V_*&=r_1r_2(r_1^2+r_2^2),& K_*&=r_1^4+r_2^4-r_1^2r_2^2-2V_*,\\
 \delta_T&=T_*-T,&\delta_V&=V_*-V,& (x,y)&=(r_1^2-h^2,r_2-k).
\end{align*}
Thus $0\le\delta_T\le2T_*$, $0\le\delta_V\le2V_*$. The subscripts $T,V$ below refer to these phase losses. Write the increments from $(h,k)$ to $(r_1,r_2)$ of $T_*,V_*,K_*$ as $\mathsf t_x x+\mathsf t_y y$, $\mathsf v_x x+\mathsf v_y y$, $\kappa_x x+\kappa_y y$ respectively, where subscripts label coefficients. With $\theta=h/(r_1+h)$ and $\eta=hq\theta$, they are
\begin{align*}
 \mathsf t_x&=k+k\eta,& \mathsf t_y&=r_1^2+r_1(r_2+k),\\
 \mathsf v_x&=k(r_1+h\theta)+k^2\eta,& \mathsf v_y&=r_1(r_1^2+r_2^2+r_2k+k^2),\\
 \kappa_x&=r_1^2+h^2-k^2-2\mathsf v_x,&
 \kappa_y&=(r_2+k)(r_2^2+k^2-r_1^2)-2\mathsf v_y.
\end{align*}
After subtracting the linear parts at the distinguished point, the remainders have the form $\mathsf t_{xx}x^2+\mathsf t_{xy}xy+\mathsf t_{yy}y^2$ and similarly for $\mathsf v,\kappa$. The exact coefficients are
\begin{align*}
 \mathsf t_{xx}&=-q^2\theta^2h/2,&\mathsf t_{xy}&=1+2\eta,& \mathsf t_{yy}&=r_1,\\
 \mathsf v_{xx}&=\eta(1-\theta/2)-q^2\theta^2hk/2,& \mathsf v_{xy}&=r_1+h\theta+3k\eta,&\mathsf v_{yy}&=r_1(r_2+2k),\\
 \kappa_{xx}&=1-2\mathsf v_{xx},&\kappa_{xy}&=-2k-2\mathsf v_{xy},&
 \kappa_{yy}&=r_2^2+2r_2k+3k^2-r_1^2-2\mathsf v_{yy}.
\end{align*}
These identities follow by expanding first in $y$ and using $(r_1-h)(r_1+h)=x$. At $r_1=h=0$ one may take any $\theta\in[0,1]$. In particular the formulas have no uncontrolled division at the return.

At the distinguished mean put $(c_1,c_2,c_3,c_4,c_5)=(2H_0+\zeta,B_1,C_1,D_1,1)/N$. These are the coefficients of Section~\ref{sec:E} with $N$ in place of $N_E$ and the current $u,M$. Form
\begin{align*}
 \mathcal U_0&=c_1+2mc_4+c_5(m^2-3p),& \mathcal U_T&=-2c_4-4mc_5,& \mathcal U_V&=2c_5,\\
 \mathcal U_x&=-3c_4+4c_5\mathsf t_x,& \mathcal U_y&=-3c_4(r_2+k)+4c_5\mathsf t_y,\\
 \mathcal V_x&=c_2+2c_4\mathsf t_x+c_5\kappa_x,& \mathcal V_y&=c_3(r_2+k)+2c_4\mathsf t_y+c_5\kappa_y .
\end{align*}
Subtracting \eqref{eq:fourier} at the two vectors gives the following exact expansion. The indexed letters $\mathsf f,\mathsf g$ denote coefficients. We use $F_m,G_m$ for derivatives.
\begin{align*}
 F&=\mathsf f_m m+\mathsf f_x x+\mathsf f_y y+\mathsf f_T\delta_T+\mathsf f_V\delta_V,\\
 \mathsf f_m&=1+\re(\mathcal U_x x+\mathcal U_y y+m\mathcal U_0),\qquad
 (\mathsf f_x,\mathsf f_y,\mathsf f_T,\mathsf f_V)=\re(\mathcal V_x,\mathcal V_y,\mathcal U_T,\mathcal U_V) .
\end{align*}
By \eqref{eq:B} the linear terms in $m,x,y$ vanish in $G$. At zero amplitude this follows directly from $B_1=-N$. Thus
\begin{align*}
 G&=\mathsf g_{mm}m^2+m(\mathsf g_x x+\mathsf g_y y)+\mathsf g_{xx}x^2+\mathsf g_{xy}xy+\mathsf g_{yy}y^2+\mathsf g_T\delta_T+\mathsf g_V\delta_V,\\
 (\mathsf g_{mm},\mathsf g_x,\mathsf g_y,\mathsf g_T,\mathsf g_V)&=-\im(\mathcal U_0,\mathcal U_x,\mathcal U_y,\mathcal U_T,\mathcal U_V),\\
 \mathsf g_{xx}&=-\im(2c_4\mathsf t_{xx}+c_5\kappa_{xx}),\qquad \mathsf g_{xy}=-\im(2c_4\mathsf t_{xy}+c_5\kappa_{xy}),\\
 \mathsf g_{yy}&=-\im(c_3+2c_4\mathsf t_{yy}+c_5\kappa_{yy}) .
\end{align*}
All coefficients here can depend on the variables. When $\mathsf f_m>0$ and $F=0$, put
\[
 (\mathsf m_x,\mathsf m_y,\mathsf m_T,\mathsf m_V)=-(\mathsf f_x,\mathsf f_y,\mathsf f_T,\mathsf f_V)/\mathsf f_m,\quad
 n=\mathsf m_x x+\mathsf m_y y,\quad m=n+\mathsf m_T\delta_T+\mathsf m_V\delta_V .
\]
It follows exactly that
\begin{align*}
 G&=\mathcal Q(x,y)+(\mathsf g_T+\mathsf m_T \Theta)\delta_T+(\mathsf g_V+\mathsf m_V \Theta)\delta_V,\\
 \Theta&=\mathsf g_{mm}(m+n)+\mathsf g_x x+\mathsf g_y y,\\
 \mathcal Q&=\mathsf g_{mm}n^2+n(\mathsf g_x x+\mathsf g_y y)+\mathsf g_{xx}x^2+\mathsf g_{xy}xy+\mathsf g_{yy}y^2 .
\end{align*}
In \code{arcB/proof.cpp}, \code{test} subdivides the box in $h,r_1,r_2,m$. Discard boxes contradicting \eqref{eq:variance}, $F=0$ or $G\le0$. If $\mathsf g_T,\mathsf g_V>0$, bound each phase loss using $G\le0$ and nonnegativity of the other. When $\mathsf f_m>0$, intersect the interval for $m$ with the formula above. Test the new expression for strict positivity, or require both phase coefficients positive and $\mathcal Q$ positive definite by its two diagonal entries and determinant. Of 6094 visited boxes, 1675 close by positive definiteness. None remain undecided.

Equality forces $x=y=m=\delta_T=\delta_V=0$. At $h=0$ this gives the circulant. Otherwise $r_1=h>0$ and $r_2=k>0$. With phases $\varphi,\psi$ of $Z,W$, the condition $\delta_T=0$ gives $2\varphi-\psi\equiv\varphi+2\psi\equiv0\pmod{2\pi}$. The five possibilities are exactly cyclic shifts.

For the Hessian assertion, freeze $u$ and $N$ at a distinguished point with $h>0$. In positive real modes $\delta_T=\delta_V=0$ identically. Since $F_m=1$ at the point, eliminate $m$ and take $x=r_1^2-h^2$, $y=r_2-k$ as local coordinates. The quadratic part of the reduced $G$ is $\mathcal Q$ evaluated with the coefficients at $m=x=y=0$. Indeed those coefficients are smooth near the point and each multiplies a quadratic monomial. A box containing the distinguished solution cannot close by a strict exclusion or an empty intersection. Hence it closes by the positive definiteness test in \code{test}. This proves the assertion, including at $h=h_*$, where the variance inequality is still strict.
\end{proof}

For every admissible competitor \eqref{eq:variance} follows from Parseval and $\sum w_i^2\le\sum w_i$. At the distinguished vector it holds strictly, even at $s=1$, since four weights are fractional. At the distinguished point in the full cube $F_m=1,G_m=0$ and the fifteen inward derivatives of $G$ are positive by \code{inward}. Section~\ref{sec:isolate} applies with the mean as the eliminated variable.

\section{The two arcs with a saturated middle chord}\label{sec:T}
The same calculation treats both arcs. On $T_1$ we have $\ell,\nu\ge0$, and on $T_2$ we have $\nu=0$, $\ell\ge0$. Write a competitor as
\[
 w=(1-z,\tilde a+\alpha,\tilde b+\beta,\tilde b-\beta,\tilde a-\alpha),\quad
 \tilde a=a+x,\quad \tilde b=b+y,\quad c=1-z .
\]
Use $F=-\re P$ and $G=[P,\chi_a]$, with $\chi_a$ frozen at the distinguished solution. These are independent coordinates because $\re \chi_a<0$.
\begin{cert}[Local comparison on the five-chord face]\label{cert:T}
Suppose $|x|,|y|,|\alpha|,|\beta|,z\le1/20$, $z\ge0$ and $\tilde b\ge0$. On $T_1$ also require $|\beta|\le y$. Then $F=0$ implies $G\ge0$, with equality only at $x=y=z=\alpha=\beta=0$.
\end{cert}
\begin{proof}
Expansion of \eqref{eq:quartic} at the distinguished vector gives the following identity. Subscripts on $C$ label monomials. The coefficients may themselves depend on the deviations.
\begin{align*}
 P={}&2\chi_a x+2\chi_b y-\chi_s z+C_{xx}x^2+C_{yy}y^2+C_{xy}xy+C_{xz}xz+C_{yz}yz\\
 &+C_{\alpha\alpha}\alpha^2+C_{\beta\beta}\beta^2+2\zeta\alpha\beta,\\
 C_{xx}={}&u^2+(1+2b)u+2b+b^2,\qquad C_{yy}=u^2+(1+2a)u+2a+a^2+\zeta,\\
 C_{xy}={}&4u^2+(6+4a+4b)u+2+4ab+4(a+b)+2(\zeta+b)x+2(\zeta+a)y+xy,\\
 C_{xz}={}&-2(u^2+(a+2b)u+\zeta+2ab+b^2)-(u+2b)x-4(u+a+b)y-2(x+y)y,\\
 C_{yz}={}&-2(u^2+(b+2a)u+2ab+a^2)-(u+2a)y,\\
 C_{\alpha\alpha}={}&-u^2-(c+2\tilde b)u-2c\tilde b-\tilde b^2+\beta^2,\qquad
 C_{\beta\beta}=-u^2-(c+2\tilde a)u-2c\tilde a-\tilde a^2-\zeta .
\end{align*}
For $z_0\in\C$ put $\mathcal G(z_0)=[z_0,\chi_a]$. With $F=0$ we have
\begin{align*}
 f&=-\re(2\chi_a+C_{xx}x+C_{xy}y+C_{xz}z),\quad
 p_y=\re(2\chi_b+C_{yy}y+C_{yz}z)/f,\; p_z=-\re \chi_s/f,\\
 n&=p_yy+p_zz,\qquad x=n+\re(C_{\alpha\alpha}\alpha^2+C_{\beta\beta}\beta^2+2\zeta\alpha\beta)/f .
\end{align*}
The test below verifies $f>0$. Replacing $x$ by $n$ in the symmetric quadratic part and factoring out $x-n$ yields two quadratic forms. The signs $+$ and $-$ label the symmetric and antisymmetric variables, respectively.
\begin{align}
 G&=\ell z+\nu y+A_+y^2+B_+yz+C_+z^2+A_-\alpha^2+2J_-\alpha\beta+C_-\beta^2,\label{eq:twoforms}\\
 A_+&=\mathcal G(C_{xx}p_y^2+C_{xy}p_y+C_{yy}),\quad
 B_+=\mathcal G(2C_{xx}p_yp_z+C_{xy}p_z+C_{xz}p_y+C_{yz}),\notag\\
 C_+&=\mathcal G(C_{xx}p_z^2+C_{xz}p_z),\quad H_*=\mathcal G(C_{xx}(x+n)+C_{xy}y+C_{xz}z)/f,\notag\\
 (A_-,J_-,C_-)&=(\mathcal G+H_*\re)(C_{\alpha\alpha},\zeta,C_{\beta\beta})\quad\text{componentwise}.\notag
\end{align}
For a box put $z_*=\max(\sup z,2^{-11})$ and $y_*=\max(\sup y,2^{-11})$. We have $\ell z\ge(\ell/z_*)z^2$. On $T_1$, $\nu y\ge c_0(y^2+\beta^2)$ with $c_0=\nu/(2y_*)$. On $T_2$ put $c_0=0$. It suffices that
\begin{equation}\label{eq:forms}
 A_->0,\quad A_-(C_-+c_0)>J_-^2,\quad A_++c_0>0,\quad
 4(A_++c_0)(C_++\ell/z_*)>B_+^2 .
\end{equation}
The routines \code{local::test} in \code{t1.cpp} and \code{t2.cpp} cover the parameter and $x,y,z$ intervals, enclosing the antisymmetric variables over their full permitted ranges. They discard impossible boxes, intersect the interval for $x$ with its formula above and test \eqref{eq:forms}, splitting if necessary. On end boxes intersect the switching quantities with their known nonnegative ranges. For $T_1$ and $T_2$, respectively, 1684 out of 4073 and 11252 out of 27115 boxes close by the two forms. All other boxes are discarded or subdivided. Equality requires $y=z=\alpha=\beta=0$, then $x=0$.
\end{proof}
Here $F_x=-2\re \chi_a>0$, $G_x=0$. The inward tests give positive derivatives for all fifteen nonchord directions on $T_2$. On $T_1$ they cover fourteen directions. For a decrease $r$ of the cycle weight $w_{01}$ the derivative is $a\ell$, as seen below. Thus Section~\ref{sec:isolate} proves isolation except at the left end of $T_1$.

\subsection{The two weights in row zero}\label{sec:row}
At that end two derivatives vanish simultaneously. Keep the two small chords zero and allow $r,z\ge0$ to vary. Put $\epsilon=r+z$, $v_T=z+r(\tilde a+\alpha)$. Expansion in row zero gives
\[
 P=(\zeta-\epsilon)(\mathcal C_{\tilde a}(u)-u\alpha^2)+v_T,\qquad
 \widetilde P=\frac{\zeta P}{\zeta-\epsilon}=2\chi_a x+u\zeta(x^2-\alpha^2)+v_T\frac \zeta{\zeta-\epsilon}.
\]
For $|x|,|\alpha|,r,z\le1/20$ we have $0\le v_T\le \epsilon\le1/10$. Throughout $T_1$, \code{extra} verifies
\begin{gather*}
 -2\re \chi_a>3.3,\quad |\re(u\zeta)|<1.6,\quad 0.8<\kappa_0=-[u\zeta,\chi_a]<0.95,\\
 0<\re(\zeta/(\zeta-\epsilon))<1.1,\qquad [1/(\zeta-\epsilon),\chi_a]>0.9 .
\end{gather*}
If $\re\widetilde P=0$, then $(3.3-1.6/20)|x|\le1.6\alpha^2+1.1v_T$ and $x^2\le0.00125\alpha^2+0.245v_T^2$. Consequently
\[
 [\widetilde P,\chi_a]=\kappa_0(\alpha^2-x^2)+\ell v_T+\epsilon v_T[1/(\zeta-\epsilon),\chi_a]
 \ge0.79\alpha^2+0.66\epsilon v_T+\ell v_T .
\]
Equality at a zero forces $r=z=x=\alpha=0$. At the left join the two omitted chords have positive derivatives $\nu/2$. Since the multiplier of $P$ equals one at the standard matrix, Section~\ref{sec:isolate} now applies to these two and the fourteen remaining directions.

\section{The departing arc}\label{sec:A}
Two different comparisons are needed. On three consecutive chord positions the determinant has a useful rational normalization. For a separated triple we use a variation increasing the height.

\subsection{Three consecutive positions}
Fix $0<s\le1$ in \eqref{eq:A}. In a competing matrix take chord weights
\[
 (c,w_1,0,0,a+x-\alpha),\qquad w_1=a+x+\alpha
\]
and allow the cycle weight $w_{01}$ to decrease by $r$. All weights must be admissible. The following calculation applies if either $r=0$, or $s\ge0.79$ and $w_1\ge0.32$. Use the notation of \eqref{eq:A} and set
\[
 b_0=-\im u,\quad \mathcal K=u/B_0,\quad \eta=1-s,\quad \epsilon=1-c+r,\quad
 \xi=\epsilon-\eta,\quad v_A=r(1-w_1).
\]
The path tests in \code{a5.cpp} give
\begin{equation}\label{eq:K}
 \re \mathcal K>0,\quad \im \mathcal K>0,\quad 2-a\re \mathcal K>0,\qquad
 \varkappa|\zeta_s|^2\im \mathcal K<0.13\,b_0(2-a\re \mathcal K)^2 .
\end{equation}
For clarity, two tests that become equalities at $s=0$ are implemented by differentiation. Put
\[
 W_0=-\ip{\chi_a}{P_u u},\qquad \Delta=a(u+s)(u+a)+\zeta(a-s).
\]
Both $W_0$ and $[\Delta,\chi_a]$ vanish at zero. The code tests their positive derivatives on $[0,1/32]$ and their positive values thereafter. Indeed $P_u g=5\chi_a$ at zero and $\ip g\mu=0$. Differentiating \eqref{eq:A} gives
\[
 u'=-(\varkappa+2a')\chi_a/P_u,\qquad Y'=2(\varkappa+2a')W_0/|P_u|^2,\qquad
 \im \mathcal K=b_0(Y-1)/|B_0|^2 .
\]
This proves the required strict sign of $\im \mathcal K$ even arbitrarily close to the vertex.

Expansion of the competitor gives
\[
 P=(u+c-r)\big((u+2(a+x))D_0+u((a+x)^2-\alpha^2)\big)+\zeta-v_A .
\]
Use $\zeta=-\varkappa \zeta_s^2B_0$ and put $V_A=\xi-v_A+\eta v_A/\zeta$. Then
\begin{align}
 F-\iu G=\frac{P}{(\zeta_s-\xi)B_0}
 &=2x+\mathcal K(x^2-\alpha^2)-\frac{\varkappa \zeta_s V_A}{\zeta_s-\xi},\label{eq:three}\\
 G&=\im \mathcal K(\alpha^2-x^2)+\frac{\varkappa b_0}{|\zeta_s-\xi|^2}\mathcal B,\notag\\
 \mathcal B&=\xi^2-v_A\xi+\eta v_A\frac{|\zeta_s|^2+\eta \xi}{|\zeta|^2} .\notag
\end{align}
We claim $\mathcal B\ge0.13|V_A|^2$, with $\mathcal B=0$ only if $\xi=v_A=0$. For $r=0$ this is immediate. Otherwise $|\zeta|>1$ by the path test. Since $\xi\ge-\eta$, the fraction in $\mathcal B$ is at least $1-2\eta\re \zeta/|\zeta|^2\ge0.58$. Using $v_A\le0.68\epsilon$ yields
\[
 \mathcal B\ge \xi^2-1.5v_A\xi+(0.5/0.68)v_A^2
 \ge0.14((\xi-v_A)^2+v_A^2)\ge0.13|V_A|^2.
\]
The middle inequality follows by the determinant test and the last by $0.13(1+0.21^2)<0.14$.

Suppose $F=0$ and $G\le0$. Then $x^2\ge\alpha^2$, and $x\ge-a$ gives
\[
 |x|(2-a\re \mathcal K)\le |2x+\re \mathcal K(x^2-\alpha^2)|\le \varkappa|\zeta_s||V_A|/|\zeta_s-\xi|.
\]
Together with $\varkappa b_0\mathcal B\le|\zeta_s-\xi|^2\im \mathcal K\,x^2$ this contradicts \eqref{eq:K} unless $V_A=0$. In that case $x=\alpha=0$ and $\mathcal B=0$, so $\xi=v_A=0$. Since $w_1=a<1$, we obtain $r=0,c=s$. This proves uniqueness on the entire three-position face, including nonsymmetric competitors.

For isolation use the same normalization as in \eqref{eq:three} for all $R$. At the distinguished point $F_x=2,G_x=0$ and $G_\theta=[P_\theta,\chi_a]/|\chi_a|^2$ for any weight variation $\theta$. The derivatives of $P$ in the two zero chords are $\chi_a+\Delta$. Fourteen inward signs are checked by \code{inward}. Finally
\[
 [P_r,\chi_a]=-(1-a)\im \chi_a=\frac{(1-a)(1-s)b_0}{\varkappa|\zeta_s|^2}.
\]
If $s<1$ apply Section~\ref{sec:isolate} to all seventeen directions. Near $s=1$ retain $r$ in the comparison, which is possible since $a(1)>0.47$. This proves the second condition of Proposition~\ref{prop:cont}.

\subsection{A second variation}\label{sec:saddle}
Let $P_i=\partial P/\partial w_i$ and $P_{ij}=\partial^2P/(\partial w_i\,\partial w_j)$ at a rank-at-most-one realization on the chord face. Suppose the weights at $i$, $j=i+1$, $m=i+3$ are fractional. Put $f=|P_m|^2$ and $\mathcal T=\ip{P_i+P_j}{P_m}$. The sufficient test for a higher attainable point is
\begin{equation}\label{eq:rise}
 \ip{P_ug}{P_m}>0,\qquad
 f[P_{ij},P_m]-\mathcal T[P_{im}+P_{jm},P_m]<0 .
\end{equation}
Indeed, increase $w_i,w_j$ by the same amount and solve $P=0$ for $w_m,d$ at fixed $t$. Here $P_d$ differentiates through $u=1-5\lambda(t,d)$ at fixed weights. The implicit function theorem applies since $[P_d,P_m]=5\ip{P_ug}{P_m}/|g|>0$. Differentiating with respect to the increment at zero gives $\dot d=0$, $\dot w_m=-\mathcal T/f$ by the rank condition. Multi-affinity gives
\[
 [P_d,P_m]\ddot d=-2[P_{ij}-(\mathcal T/f)(P_{im}+P_{jm}),P_m]>0.
\]
This establishes precisely the alternative needed in Proposition~\ref{prop:cont}.

\subsection{A small box at the five-cycle}\label{sec:near}
For $0\le s\le1/128$ and all weights within $1/128$ of the unweighted cycle, let $\partial^{(j)}P$ be the derivative of $P$ in the inward direction of an entry of step $j$, in any row. Write $P_{\rm cyc}(u)=1+u+\cdots+u^4$ and $M_{\rm cyc}=\mu(\mu^2+\mu+1)(1-\iu/10)$. The routine \code{nearCycle} checks
\[
 [\partial^{(j)}P,M_{\rm cyc}]>0,\quad [\partial^{(j)}P,\partial^{(2)}P]>0\quad(j=1,3,4),\qquad
 [P_{\rm cyc}'(u)u',M_{\rm cyc}]>0 .
\]
A single interval enclosure for row zero works for every row by cyclic symmetry, so the two derivatives may be in different rows. If all chords vanish, first vary $u$ from $\mu$ along $A$ with the cycle fixed, then vary the nonchord weights inward at fixed $u$. The bracket with $M_{\rm cyc}$ increases strictly on the first step and cannot decrease on the second. This excludes a zero for $s>0$. With a positive chord and a nonchord deviation the rank is two. Thus for rank at most one only the chord face remains. The word enumeration in Section~\ref{sec:global} covers it.

\section{The global certificate and the full region}\label{sec:global}
We give the tests for the remaining weights. They apply to a continuum of spectral values. Appendix~\ref{sec:intervals} specifies the enclosures and arithmetic margins.

\begin{cert}[Face cover]\label{cert:cover}
On $E$ all realizations of types I and II are standard. On the other four pieces, with $\lambda_1$ omitted, all type I realizations of rank at most one are standard or satisfy the upward alternative of Proposition~\ref{prop:cont}.
\end{cert}
\begin{proof}
A type I face is given by a map $i\mapsto f(i)\ne i$ and fifteen binary choices. Taking the lexicographic minimum under conjugation by all 120 permutations leaves 13 maps among the $4^5$ possibilities. Type II needs only the positions $(0,1),(0,2)$ and $2^{18}$ binary fillings. There are therefore $425984$ type I faces in this list and $688128$ faces in all, with repetitions under residual symmetries allowed. One type I face is $\neig(w)$. It has $f$ a five-cycle, with the fixed ones at $i\to f^3(i)$.
These counts retain the binary fillings related by symmetries of the free positions. The $281\,016$ families in the proof of \cite[Theorem~7.2]{note} use the full relabeling symmetry for type~I. Our test uses the same convex-hull property of multi-affine polynomials, now along the candidate path and with derivative tests for competitors of small rank.

At each binary vertex compute the coefficients of \eqref{eq:quotient} by Newton's identities. On a subbox, each value of $P$ is a convex combination of the vertex values by multi-affinity. Bisecting a weight replaces the relevant coefficients by averages. For a spectral interval we enclose the vertex values as in the appendix and test strict separation from zero. In the rank-restricted passes we also enclose each derivative times the interval width by the hull of the parallel edge differences. A pair of independent columns forces at least one of the two weights to be binary. If the first is strictly fractional throughout the box, the second must equal an accessible endpoint. If there is none, discard the box. If there is just one, fix it for the purpose of recognizing a previously treated configuration. In particular the code tests all 24 directed cycles for agreement in every nonchord position.

The following rules complete the subdivision. All bounds required by a rule apply to the entire retained box.
\begin{itemize}
\item On $E$ use no rank restriction. On the chord face use Certificate~\ref{cert:tube} within distance $1/10$ of the prescribed weights. At permutations of the binary end use Section~\ref{sec:binary}.
\item On $B$ the whole chord face is covered by Certificate~\ref{cert:B}.
\item On $T_1,T_2$ rotate the largest chord to position zero, retaining ties. On the chord face use Certificate~\ref{cert:T} when all five weights differ from their prescribed values by at most $1/20$. On $T_1$ also use Section~\ref{sec:row} with $z=0$ when the only possible variations are the edge $01$ and the two adjacent chords within the stated bounds.
\item On $A$ use Section~\ref{sec:near} and the exceptional case of \eqref{eq:three} with $c=1$, $s\ge0.79$, $|w_1-a|\le1/20$ and $a>0.37$. On the chord face assign each position one of three states, zero, fractional or one. Two consecutive zeros leave three consecutive positions. Up to rotation and reversal, 24 other words remain. Reversal preserves \eqref{eq:quartic} and maps the distinguished vector to a cyclic shift. For these words use separation, rank two or \eqref{eq:rise}. A derivative test on a closed box for a specified fractional set is used only on the corresponding relatively open face. Its boundary is treated by the other words.
\end{itemize}
If no rule applies, subdivide a weight interval or the spectral interval. Table~\ref{tab:cover} gives the results. All terminal boxes pass one of the tests.
\end{proof}
\begin{table}[ht]
\centering\small
\caption{Recorded box counts. The arc passes for $B,T_1,T_2$ also traverse the redundant type II list. Some early exits precede the box counter. No unresolved boxes occurred in either run.}\label{tab:cover}
\begin{tabular}{@{}lrrl@{}}
\toprule
Pass & Primary & Replay & Source in the supplement\\
\midrule
$E$ &15\,694\,222&15\,123\,330&\code{segment/segment.cpp}\\
$B$ &1\,763\,479&1\,677\,103&\code{arcB/proof.cpp}\\
$T_2$ &6\,319\,223&7\,473\,400&\code{arcT2/t2.cpp}\\
$T_1$ &1\,817\,723&1\,564\,614&\code{arcT1/t1.cpp}\\
$A$, other faces &11\,814\,222&10\,977\,627&\code{arcA/a5.cpp}\\
$A$, 24 chord words &1\,211\,858&824\,516&\code{arcA/a5.cpp}\\
\bottomrule
\end{tabular}
\end{table}

\subsection{Completion of the proof of Theorem~\ref{th:main}}
\label{sec:complete}
Lemma~\ref{lem:faces} and Certificate~\ref{cert:cover} give uniqueness on $E$. We have now verified all three conditions of Proposition~\ref{prop:cont}. Thus rigidity holds along the entire path except possibly at $\lambda_1$. As in the proof of the proposition, a higher point on the same normal would give an all-fractional realization. Thus each path point has maximal height, which is nonnegative because the edge is attainable. The projection of the constructed path onto the $t$-axis is continuous and has endpoint values 0 and 1, so it covers every $0<t<1$. On $B$, if two parameters had the same $t$ they would give the same point and hence permutation-equivalent matrices. Before saturation the unit edges determine the cycle, so $h$, the modulus of the first Fourier coefficient, is invariant. At saturation there is one more unit edge. Thus $t$ is injective on $B$ and decreases with $h$. For $0<t<\tau$ the prescribed weights are nonconstant, so the circulant at height zero is a different class. This proves strict positivity.

For completeness we derive the sector bound and the equality case at $\lambda_1$. If $Lv=\lambda v$ and $\im\lambda>0$, the convex hull of the components of $v$ is invariant under multiplication by $e^{-\epsilon\lambda}$ for $\epsilon\ge0$, because $e^{-\epsilon L}$ is stochastic. The orbit of a nonzero component puts zero in the interior. After relabelling, list the $m\le5$ extreme vertices clockwise with radii $\varrho_i$ and angular steps $\theta_i\in(0,\pi)$ (indices modulo $m$). The tangent $-\lambda v_i$ must point into the supporting half-plane of the next side. Hence
\[
 \varrho_i/\varrho_{i+1}\le\cos\theta_i+\frac{\re\lambda}{\im\lambda}\sin\theta_i .
\]
If $\re\lambda/\im\lambda$ is at most $\tan(\pi/5)$, replacing the ratio by $\tan(\pi/5)$ gives positive upper bounds $\cos(\theta_i-\pi/5)/\cos(\pi/5)$. Thus all $\theta_i-\pi/5$ lie in $(-\pi/2,\pi/2)$. Multiplication and strict concavity of $\log\cos$ give
\[
 1\le\left(\frac{\cos(2\pi/m-\pi/5)}{\cos(\pi/5)}\right)^m\le1 .
\]
Equality requires the limiting ratio, $m=5$, equal steps and equal radii. At $\lambda_1$ the velocity in each row points along the next side of the regular pentagon. Only that side can occur with positive weight, and its weight in $R$ must be one. This proves rigidity there. The same argument shows that the open segment from $0$ to $\lambda_1$ has precisely the scaled cycle realizations up to permutation.

Finally $\LL$ is invariant under conjugation by reality and under $z\mapsto1-z$ by complementation $L\mapsto I-\one\one^T/5-L$ on the quotient. The exceptional value 0 maps to 1, already in $S_5$. The row Gershgorin discs give $\re\lambda\ge0$. Applying this to the complement on the quotient gives $\re\lambda\le1$ for every nonzero eigenvalue. The matrices $c(I-\one\one^T/5)$ realize the whole real interval $0\le c\le1$.

Consider the open upper half-plane with $\re z\le1/2$. The sector bound implies that a point outside $S_5$ in this sector must be above the line through $\lambda_1,\lambda_2$ and have $t>0$. If $t>1$, the segment to $1/2$ meets the normal $t=1$ at a point with $\re z\le1/2$, hence $d\ge0$. That point is interior to the triangle of Lemma~\ref{lem:triangle}, contradicting maximality or rigidity at $\lambda_2$. For $0\le t\le1$ the whole interval from the edge to the graph is attained by mixing with $c(t)$. Together with the polygon inclusion \cite{AC} and the symmetries, this proves the asserted description. \hfill$\square$

\begin{cor}
\label{cor:all}
Every nonreal boundary point of $\LL$ has exactly one realization up to permutation. With labels retained, the count is $120$ on each of the four open curved parts (including their internal joins) and $24$ at every other nonreal boundary point.

The real boundary points are $0$ and $1$. Every standardized Laplacian realizes $0$. It realizes $1$ if and only if there are two disjoint nonempty sets of vertices such that every arc leaving either set has weight one in $R=5L$.
\end{cor}
\begin{proof}
Theorem~\ref{th:main} and the sector equality case treat the upper left part of the boundary. Both conjugation and complementation preserve the classification up to permutation for nonreal eigenvalues, which gives the first assertion. For the counts, when only the cycle has unit weights, every automorphism is a rotation, and any nonconstant chord vector excludes all nontrivial rotations. With a single additional unit chord, the unique vertex with two outgoing unit edges and the unique vertex with two incoming unit edges identify its ends. Removing it leaves a cycle with a fixed vertex. At $\lambda_2$ the unit outneighbors of a vertex are ordered by the edge between them, so the automorphisms are again just the rotations.
The polygon contains $(0,1)$ in its interior. To see the assertion at $1$, take a real nonzero vector $v$ with $Lv=v$ and write $v_{\rm av}=\sum_i v_i/5$. At a maximum coordinate,
\[
 v_i=\tfrac15\sum_{j\ne i}w_{ij}(v_i-v_j)\le v_i-v_{\rm av},
\]
and the reverse inequality holds at a minimum. Thus $v_{\rm av}=0$ and equality holds at both extremes. The maximum and minimum sets have the stated property. Conversely, in the complementary Laplacian $L^c=I-\one\one^T/5-L$ both sets have no outgoing arcs. Each corresponding diagonal block has zero row sums, so a nonzero left nullvector of each block extends by zero to a left nullvector of $L^c$. Hence $\dim\ker L^c\ge2$, and a nonzero vector in $\ker L^c\cap\one^\perp$ satisfies $Lv=v$. This argument at $1$ works in every order $n\ge2$ with $5$ replaced by $n$.
\end{proof}

\section{Implicit equations and the degrees of the arcs}\label{sec:algebra}
This section certifies the algebraic description independently of the face enumeration. An implicit equation alone does not select the boundary. The selection is always by Section~\ref{sec:path}.

Retain the remainder vectors $\boldsymbol\psi,\mathbf v$ of \eqref{eq:join}. The remainder at arbitrary $s$ is $\boldsymbol\psi+(s-1)\mathbf v$. Define
\[
 \mathcal F(a,b)=\det(\boldsymbol\psi,\mathbf v),\qquad \mathcal R(b)=\res_a(\psi_0,\psi_1),\qquad
 \mathcal D(b)=\disc_a \mathcal F(a,b).
\]
The variables $X,Y$ are suppressed. At a zero of the remainder, $\mathcal F_a$ is the determinant of the remainder of $\Psi_a$ with $\mathbf v$, and similarly for $\mathcal F_b$. It follows that
\begin{equation}\label{eq:elim}
\begin{array}{c|l}
 A & \disc_a \mathcal F(a,0)=0\\
 T_1 & X^2(Y-2)^2+2XY(1-Y)+(1-4Y)(1-Y)^2=0\\
 T_2 & \disc_b \mathcal R(b)=0\\
 B & \disc_b \mathcal D(b)=0 .
\end{array}
\end{equation}
For $A$ use $\mathcal F=\mathcal F_a=0$. The second equation is immediate from \eqref{eq:cubic}. For $T_2$, write $\mathcal R=U_0 \psi_0+U_1 \psi_1$ by the Sylvester identity. Differentiating in $a$ at a common root gives $(U_0,U_1)\cdot \boldsymbol\psi_a=0$. Since $\boldsymbol\psi_a\ne0$ and $\boldsymbol\psi_b$ is collinear with it, differentiation in $b$ gives $\mathcal R_b=0$. On $B$ we have $\mathcal F=\mathcal F_a=\mathcal F_b=0$. Translate $a$ by the value at this point. The constant term of the translated polynomial is stationary in $b$ and its linear term vanishes at the point. The discriminant belongs to the ideal generated by the constant term and the square of the linear term, since at zero constant term $\disc_a(a\,Q(a))=Q(0)^2\disc_a Q(a)$, where $Q(0)$ is the linear coefficient of $a\,Q(a)$. Hence $\mathcal D=(\mathcal D)_b=0$. These arguments use fixed-degree discriminants and remain valid at specializations where a leading coefficient vanishes.

\begin{cert}[Selection of the factors]\label{cert:alg}
The polynomials $H_A,H_{T_1},H_{T_2},H_B$ supplied in \code{A.txt}, \code{T1.txt}, \code{T2.txt}, \code{B.txt} are absolutely irreducible and vanish on the respective arcs. Their degrees are as follows.
\begin{center}
\begin{tabular}{@{}lrrrr@{}}
\toprule
 & $\deg_X$ & $\deg_Y$ & Number of terms & $\max\{i+2j:X^iY^j\text{ occurs}\}$\\
\midrule
$A$&10&10&88&20\\
$T_1$&2&3&9&6\\
$T_2$&22&13&183&26\\
$B$&39&21&497&44\\
\bottomrule
\end{tabular}
\end{center}
\end{cert}
\begin{proof}
The module \code{junction.py} constructs the two remainders in the basis $1,z$ by the recursion $(b_0,b_1)\mapsto(c-Yb_1,b_0+Xb_1)$ for multiplication by $z$ and addition of $c$. The script \code{curves.py} checks the degrees and the following identities over $\Z$. The first discriminant in \eqref{eq:elim} equals $16(1+X+Y)H_A$ and $1+X+Y=|1+u|^2>0$. The second polynomial is $H_{T_1}$. Direct division verifies $H_{T_2}\mid\disc_b \mathcal R$.

The double discriminant for $B$ is substantially larger. We give the details of the divisibility test because interpolation from a small number of specializations can suggest an incorrect component. The polynomial $\mathcal D$ has degree 22 in $b$ and total degree at most 24 in $b,X,Y$. The discriminant of a degree-22 polynomial has ordinary degree 42 in its coefficients and weight $22\cdot21$ if the coefficient of $b^i$ has weight $i$. Hence
\[
 \deg_{X,Y}(\disc_b \mathcal D)\le42\cdot24-22\cdot21=546 .
\]
The proposed $H_B$ has total degree 39 and leading coefficient 432 in $X$ of degree 39. Division in $X$ cannot increase total degree. It therefore suffices to prove zero remainder on 547 distinct lines $Y=j$.

For each integer $-273\le j\le273$ compute the fixed-degree discriminant at each of the 547 integers $X$ in the same range. If the specialized degree is 21, use the square of the new leading coefficient times the degree-21 discriminant. Below 21 use zero. These are the values of the degree-22 discriminant by specialization. Forward differences reconstruct the complete polynomial in $X$ on each line. Exact division by $H_B(X,j)$ leaves zero in every case.

To identify the factors on the two branches, the script also checks that \emph{both cofactors are nonzero at the common join}. The shared module \code{junction.py} refines \eqref{eq:join} by a second contraction with radius $2^{-3800}$ inside the first box. The $T_2$ cofactor is evaluated directly. For $B$, interpolate the values of the 547 univariate quotients in $Y$ at this box, using ball arithmetic at 4096-bit precision. The resulting interval is contained in $(2.0502,2.0503)\cdot10^{178}$. Thus the selected factors vanish near the join, and real analyticity gives vanishing along the two entire paths.

\paragraph{Absolute irreducibility.}
For any one of these polynomials $H$ write $J(x,y)=H(2x,x^2+y^2)$, where $x=\re u$ and $y=\im u$. Its total degree is bounded by the last column of the certificate. For each row of the following table put $f(x)=J(x,mx+\beta)\bmod p$. The last two columns give a point $P_0$ of the reduced curve and its gradient, both over $\mathbb F_p$.
\[
\begin{array}{c|rrrrr|cc}
 &m&\beta&p&n=\deg f&[x^n]f&P_0&\nabla J(P_0)\\\hline
 A&1&1&19&20&6&(3,0)&(1,0)\\
 T_1&2&2&7&6&6&(-2,1)&(3,2)\\
 T_2&2&1&29&26&6&(2,2)&(23,22)\\
 B&2&1&29&44&16&(1,2)&(5,17)
\end{array}
\]
In each case \code{irreducible.py} checks by polynomial arithmetic in $\mathbb F_p[x]$ that
\[
 \gcd(f,x^{p^i}-x)=1 \qquad (1\le i\le\lfloor n/2\rfloor).
\]
Starting with $x$, take successive $p$th powers modulo $f$ and use Euclidean division for the gcds. If $f$ were reducible, it would have an irreducible factor of degree $i\le n/2$. Any root of this factor belongs to $\mathbb F_{p^i}$ and is a zero of $x^{p^i}-x$, a contradiction.

Since $n$ attains the total degree bound, neither reduction modulo $p$ nor restriction to the line lowers the degree. A factorization of the reduction of $J$ over $\mathbb F_p$ would therefore restrict to a nontrivial factorization of $f$. Thus the reduction is irreducible over $\mathbb F_p$.

The same script checks $J(P_0)=0$ and the displayed gradients using $J_x=2H_X+2xH_Y$ and $J_y=2yH_Y$. Each reduced curve has a smooth rational point. Its geometric components form one Frobenius orbit by irreducibility over $\mathbb F_p$. The unique component through the smooth rational point is fixed by Frobenius. Hence there is only one component, and smoothness excludes multiplicity.

It follows that $J$ is absolutely irreducible in characteristic zero. If $J$ factored over $\C$, it would factor over $\overline{\Q}$ by the Nullstellensatz applied to the coefficient equations with nonzero leading coefficients. Work over a number field containing the coefficients of the factors and localize at a prime above $p$. Scale the factors to be primitive there. Their reductions have nonzero product, so the remaining scalar is a unit since $J$ has nonzero reduction. Total degree is preserved for $J$ and hence for both factors, a contradiction. The substitution $(X,Y)=(2x,x^2+y^2)$ is injective over $\C$ and preserves nonconstancy, so $H$ is absolutely irreducible as well. The change from $u$ to $\lambda$ is invertible and affine over $\Q$. Any nonzero polynomial vanishing on the arc shares infinitely many points with this curve and hence contains it as a component. This proves minimality of the degrees in Theorem~\ref{th:geom}.
\end{proof}

\section{Geometry of the cap}\label{sec:geometry}
\subsection{Slopes and changes of constraint}
Along $A,T_1,T_2$ the differentiated equation gives $P_u u'\in\R \chi_a$. On $B$ use $P_u u'\in\R N$ instead. For the corresponding vector $v=\chi_a$ or $N$, put $F_1=[P_u g,v]$, $G_1=\ip{P_ug}{v}>0$. At points where $t'\ne0$, taking the bracket of $P_u u'$ with $v$ and using \eqref{eq:coord} gives
\begin{equation}\label{eq:slope}
 D'(t)=\frac{|g|}{5}\frac{F_1}{G_1},\qquad
 D''(t)=\frac{|g|}{5t'}\frac{F_1'G_1-F_1G_1'}{G_1^2},
\end{equation}
where primes on the right refer to the branch parameter ($s,a,b,h$ on $A,T_1,T_2,B$, respectively).

Certificate~\ref{cert:path} gives regularity of the projection on $A,T_1,T_2$. The next test gives it on $B$ for $h>0$. At the three internal switches the two vectors defining the slope are collinear, so \eqref{eq:slope} gives common tangents.

\paragraph{Strict convexity of the returning arc.}
Put $\Xi=g\phi_u/N$ on $B$, with both partial derivatives $\phi_u$ and $N=\phi_M$ taken at fixed modes. Primes on path quantities now denote differentiation in $h$. Certificate~\ref{cert:path} gives $\re\Xi>1/2$. Wherever $t'\ne0$, \eqref{eq:slope} becomes
\[
 D'(t(h))=-\frac{|g|}{5}\frac{\im \Xi}{\re \Xi}.
\]
The routine \code{convexB} in \code{arcB/proof.cpp} verifies the following two strict inequalities on the extended path for $0<h\le259/1024$, with the quotients extended continuously at zero,
\begin{equation}\label{eq:bconvex}
 \frac{t'}h<0,\qquad
 |N|^2[\phi_u,(\phi_u)'/h]-|\phi_u|^2[N,N'/h]>0 .
\end{equation}
The first inequality ensures $t'<0$ for $h>0$. Dividing the second expression by $|\phi_u N|^2$ gives $(\arg\Xi)'/h$. Hence $D'(t(h))=-(|g|/5)\tan(\arg\Xi)$ decreases with strictly negative derivative for $h>0$, and $D''(t)>0$ throughout the interior of $B$.

For the interval check use $\mathbf z=(x,v,M)$ with $x=\re u$ and $v=0.32492x-1.05146-\im u$ as in Appendix~\ref{sec:intervals}. After substituting $k=h^2q$, each of $\phi,N,U,\phi_u$ has the form $\mathcal P^{[0]}(\mathbf z)+h^2 \mathcal P^{[2]}(\mathbf z,h,q)$. At fixed $\mathbf z$ its derivative along $(h,q(h))$, divided by $h$, is
\[
 2\mathcal P^{[2]}+h(\partial_h \mathcal P^{[2]}+q'\partial_q \mathcal P^{[2]}).
\]
Apply this rule and the product rule to $f=(\re\phi,\im\phi,[U,N])$. Use the enclosure for $q'$ from the four-equation system \eqref{eq:B}. On every accepted parameter interval the program checks that $\det f_{\mathbf z}$ excludes zero and uses Cramer's rule to solve
\[
 f_{\mathbf z}\,(\mathbf z'/h)=-(\partial_h f+q'\partial_q f)/h .
\]
The resulting enclosures give $t'/h=-\ip{u'/h}{g}/|g|^2$ and the total derivatives in \eqref{eq:bconvex}, without division by an interval containing zero.

\paragraph{Monotonicity and maximum.}

On $A$, the geometry pass in \code{a5.cpp} verifies that $M_1=F_1'G_1-F_1G_1'$ is positive initially and negative finally. In every interval allowing a zero it verifies $M_1'=F_1''G_1-F_1G_1''<0$ by differentiating \eqref{eq:A} twice. Thus there is precisely one inflection, with $0.1369551<t<0.1369555$. Since $F_1(0)=0$ and $F_1(1)<0$ in parameter $s$, there is exactly one interior maximum on $A$. All boxes permitting $M_1=0$ have $s>1/4$. Hence $F_1/G_1$ increases strictly from zero up to at least $s=1/4$. In the search for the interior maximum we may thus omit boxes contained in $[0,1/8]$. The remaining boxes permitting $F_1=0$ give
\begin{equation}\label{eq:coarse}
 0.24877731<t_{\max}<0.24877736,\qquad
 0.0024848864<D(t_{\max})<0.0024848867 .
\end{equation}

On $T_1$ the interval tests give $D'<0$ and $-0.97<D''<-0.93$. On $T_2$ they give $0.158<D''<0.232$. At $q_1$ we have $\Xi=1$ by differentiating $\Phi_0(\mu-tg,t)=0$ at $t=\tau$. Thus $D'$ tends to zero from the left and agrees with the slope on $E$. By the mean value theorem the one-sided derivative at $q_1$ is zero as well. By \eqref{eq:bconvex} and continuity of $D'$ at the joins, $D'$ is strictly increasing on $[0,t_0]$, strictly decreasing on $[t_0,t_{12}]$ and strictly increasing on $[t_{12},\tau]$. This proves all three assertions about convexity and concavity in Theorem~\ref{th:geom}. In particular $D$ decreases strictly from its maximum on $A$ to $q_1$. Orthogonal projection of a cap point onto the edge gives its nearest point of the convex polygon. The symmetries therefore give exactly four maximizers of the distance from $S_5$.

\begin{table}[ht]
\centering\small
\caption{One-sided second derivatives in the edge coordinate $t$. All displayed intervals are outer bounds.}\label{tab:curv}
\begin{tabular}{@{}lll@{}}
\toprule
Join & From the left & From the right\\
\midrule
$A,T_1$ & $(-0.407,-0.406)$ & $(-0.960,-0.959)$\\
$T_1,T_2$ & $(-0.941,-0.940)$ & $(0.196,0.197)$\\
$T_2,B$ & $(0.194,0.195)$ & $(1.679,1.680)$\\
$B,E$ & $C(5+4\sqrt5)/4$ & $0$\\
\bottomrule
\end{tabular}
\end{table}

For the first three joins, the checks in \code{t1.cpp} and \code{t2.cpp} use the following identity to obtain the second derivative on a less constrained branch. In the symmetric family eliminate the side weight $a$ and height $d$ using $F=-\re P=0,G=[P,\chi_a]=0$, holding the normalizing vector fixed at the join. Here $G_1$ uses $v=\chi_a$. This is regular, since $F_a>0$, $G_a=0$ and $G_d=5G_1/|g|>0$. If needed, eliminate a further free weight by stationarity. Denote the resulting height by $\mathcal H(t,\eta)$, where $\eta$ measures release of a constraint. At the join $\mathcal H_\eta=0$ and the stationary branch has second derivative exceeding that on $\eta=0$ by
\begin{equation}\label{eq:jump}
 -\mathcal H_{t\eta}^2/\mathcal H_{\eta \eta}=\frac{(\dd\gamma_{\rm sw}/\dd t)^2}{2\mathfrak qG_d}.
\end{equation}
Here $\mathcal H_\eta(t,0)=-\gamma_{\rm sw}(t)/G_d(t)$ with the normalizing vector chosen at the constrained solution for each $t$, and $\mathcal H_{\eta \eta}=-2\mathfrak q/G_d$ at the join. This follows by differentiating $\mathcal H_\eta(t,\eta(t))=0$. For the three joins in order, $(\eta,\gamma_{\rm sw},\mathfrak q)$ is
\[
 \left(1-s,\ell,[1/\zeta,\chi_a]-\kappa_0/(-2\re \chi_a)^2\right),\quad
 (b,\nu,A_+),\quad
 \left(1-s,\ell,C_+-B_+^2/(4A_+)\right).
\]
The first value follows from Section~\ref{sec:row} at $r=0$. The others follow from \eqref{eq:twoforms} at zero deviations, using a Schur complement in the third case. This gives Table~\ref{tab:curv}.

\subsection{Checks from the implicit equations and refinement of the maximum}
With $C$ as in Theorem~\ref{th:geom}, put $\mathfrak g=3+\rho=|g|^2$, so $C=\mathfrak g/10$, and set $\widehat d=d/C$. Equation~\eqref{eq:coord} gives
\begin{equation}\label{eq:XYheight}
 X=\rho-\mathfrak g t+(1+2\rho)\widehat d/2,\qquad
 Y=(1+\mathfrak g\widehat d/2)^2+\mathfrak g t^2 .
\end{equation}
For each arc let $\widehat H(t,d)=H(X,Y)$ with this substitution. Wherever $\widehat H_d\ne0$, implicit differentiation gives
\[
 D'=-\frac{\widehat H_t}{\widehat H_d},\qquad
 D''=-\frac{\widehat H_{tt}+2\widehat H_{td}D'+\widehat H_{dd}(D')^2}
                 {\widehat H_d}.
\]
As a check independent of \eqref{eq:jump}, \code{curvature.py} evaluates both formulas on the two sides of each of the first three joins. It bisects the isolating intervals for $p_{\mathrm{L}},p_{\mathrm{R}}$ with rational arithmetic, uses \eqref{eq:cubic} for the corresponding points and uses the refined box of \eqref{eq:join} for the third. At all six evaluations the denominator excludes zero and the bounds on $D''$ agree with Table~\ref{tab:curv}.

For the maximum take $H=H_A$. The maximizer lies in the interior of $A$, where $D'=0$. Differentiating $\widehat H(t,D(t))=0$ and using \eqref{eq:coarse} thus locates a solution of
\[
 \widehat H=\widehat H_t=0
\]
in the square of radius $3\cdot10^{-8}$ in the maximum norm about
$(0.248777335,0.00248488655)$. As in \eqref{eq:join}, \code{peak.py} uses the inverse Jacobian at the center. It bounds the contraction factor by $1/2$ and the center displacement by half the radius. To limit cancellation the polynomial is first translated to the corresponding $(X,Y)$ center. Throughout the square $\widehat H_d$ excludes zero and $-\widehat H_{tt}/\widehat H_d<0$. Seven Newton steps propose a new center. A second contraction in a square of radius $2^{-400}$ inside the first isolates the same solution. Direct interval comparison gives the bounds of Theorem~\ref{th:geom}.

\subsection{Departure and return}
\label{sec:ends}
At the vertex the analytic expansion is
\begin{equation}\label{eq:start}
 D(t)/C=t^2/4-5\rho t^3/16+(191\rho-427)t^4/256+O(t^5).
\end{equation}
Write $w=5M\mathbf p$ with $\sum p_i=1$, so that $M$ is the mean chord weight. Put $J=J_{\mathbf p}$, $e=e_2(\mathbf p)$, $f=e_3(\mathbf p)$. In \eqref{eq:quartic} substitute $u=\mu-g(M+u_2 M^2+u_3 M^3+u_4 M^4)$, equate coefficients and invert $t=\re((\mu-u)/g)$. For fixed proportions $\mathbf p$ on the three-position face the resulting height $d(t;\mathbf p)$ satisfies
\[
 d(t;\mathbf p)/(Ct^2)=5J-1+tK_3+t^2K_4+O(t^3),\qquad
 K_3=\rho(25f+25J^2+5J-50eJ).
\]
By Theorem~\ref{th:main}, for small $t>0$ the maximum $D(t)$ is attained on the symmetric triple
\[
 \mathbf p=\left(z,\frac{1-z}{2},0,0,\frac{1-z}{2}\right).
\]
Here $J=z(1-z)$, so the leading coefficient
\[
 5J-1=5z(1-z)-1=\frac14-5\left(z-\frac12\right)^2
\]
has a unique maximum at $z=1/2$. Substituting $e=J+(1-z)^2/4$ and $f=z(1-z)^2/4$ gives
\[
 K_3(z)=\rho\left(5J-25J^2+25(z-2J)\frac{(1-z)^2}{4}\right).
\]
Thus $K_3'(1/2)=25\rho/16$. The normalized height is analytic in $(t,z)$ near $\{0\}\times[0,1]$ by simplicity of the root at $t=0$ and $t=M+O(M^2)$. Hence the maximizing proportion tends to $1/2$. Differentiating with respect to $z$ gives $0=-10(z-1/2)+tK_3'(z)+O(t^2)$ at the maximum. Thus $z=1/2+5\rho t/32+O(t^2)$ and the quartic coefficient is $K_4(1/2)+K_3'(1/2)^2/20$. The exact substitutions in \code{exit\_series.py} give
\[
 K_4(1/2)=\frac{191\rho-427}{256}-\frac1{20}\left(\frac{25\rho}{16}\right)^2,
\]
which proves \eqref{eq:start}. In particular $s=5t/2+O(t^2)$ and $a=5t/4+O(t^2)$.

At $q_1$ use real Fourier modes $h,k$ and write $k=q h^2$, $t=\tau-\kappa h^2$. The equations determine $M$ and $d$ analytically for given $t,h,k$ near the circulant. At the circulant $\phi_M=g\phi_u$ and $\phi_d=-5\iu g\phi_u/|g|$, so these two columns are independent over $\R$. At fixed $t$, stationarity in either mode is equivalent to collinearity of its derivative of $\phi$ with $\phi_M$, by implicit differentiation. For bounded $\kappa,q$, substitution of
$u=\mu-g(t+(\mu^4-\mu)d/(2C))$ in \eqref{eq:fourier} gives $M=t+h^2+O(h^4)$ and
\begin{align*}
 d/C&=h^4 A_4+h^5 A_5+O(h^6),\\
 A_4&=(1+\rho)\kappa-(19+23\rho)q^2/22+(8+12\rho)q/11-(4+6\rho)/11,\\
 A_5&=(8+12\rho)q^2/11+(3-\rho)q/11 .
\end{align*}
These identities are checked over the fifth cyclotomic field in \code{fourier.py}. At fixed $t$ the second mode is determined locally by stationarity. Its second derivative in the height is strictly negative by the $q^2$ coefficient. The mixed quadratic term in $h,k$ vanishes and there are no terms linear in either mode for any nearby $t$, by \eqref{eq:fourier}. Thus the stationary second mode is $h^2(q_0+O(|h|+|\delta|))$ with $q_0=(28-4\rho)/55$. Substitution yields the reduced analytic height
\[
 d/C=\alpha\delta h^2-\beta h^4+\gamma h^5+
 O(\delta^2h^2+|\delta|h^4+h^6),\quad
 \alpha=1+\rho,\;\beta=\frac{12+14\rho}{55},\quad
 \gamma=\frac{152+148\rho}{605}.
\]
In particular there is no $\delta h^3$ term, as the displayed $A_5$ is independent of $\kappa$. This Taylor argument uses bounded $\kappa$ only to extract coefficients. The indicated remainder then follows by analyticity and the absence of constant and linear terms in $h$.
Dividing the first-mode stationarity equation by $h$ gives
$\delta=2\beta h^2/\alpha+O(h^3)$. The system \eqref{eq:B} is regular at $h=0$ by the contraction test. It gives analytic solutions for both signs of $h$, with admissible weights since $\tau\in(0,1)$. Put $b_2=(5+4\sqrt5)/8$ and $b_{5/2}=\sqrt{(495+209\sqrt5)/128}$. For $\delta>0$ small, inversion on the two sides gives two solutions analytic in $\sqrt\delta$, with
\[
 h_\pm=\pm\sqrt{\alpha\delta/(2\beta)}+O(\delta),\qquad
 d_\pm/C=b_2\delta^2\pm b_{5/2}\delta^{5/2}+O(\delta^3).
\]
Indeed $\alpha\delta h^2-\beta h^4=\alpha^2\delta^2/(4\beta)-\beta(h^2-\alpha\delta/(2\beta))^2$, so the correction to the even part is only $O(\delta^3)$. The positive branch gives \eqref{eq:return} and the last row of Table~\ref{tab:curv}. The sign is decided by $\gamma h^5$, in agreement with the dihedral symmetry discussion in \cite[Section~8.1]{note}. Both points lie outside $S_5$. Only the upper one is on $\partial\LL$. The lower lies strictly inside the triangle of Lemma~\ref{lem:triangle} with the upper one as apex, since the inward normal through $q_1$ meets the real axis in $(0,1)$ and this persists nearby. By analyticity in $h$, the equation $H_B(X,Y)=0$ on $h>0$ also holds for small negative $h$.

We check both expansions directly in the implicit equations using \eqref{eq:XYheight}. For $A$ put $t=\varepsilon$ and $\widehat d=\varepsilon^2/4-5\rho \varepsilon^3/16+z\varepsilon^4$. For $B$ put $t=\tau-\varepsilon^2$ and $\widehat d=(5+4\sqrt5)\varepsilon^4/8+z\varepsilon^5$. In the two cases the first coefficients that depend on $z$ occur at orders $6$ and $10$ in $\varepsilon$, respectively. All lower coefficients vanish. After division by their leading coefficients in $z$ the two polynomials are
\[
 z-\frac{191\rho-427}{256},\qquad
 z^2-\frac{495+209\sqrt5}{128}.
\]
The script \code{jets.py} checks these identities in $\Q(\sqrt5)$ and the two endpoint resultants of Section~\ref{sec:path}. The second equation gives both signs. The choice $h>0$ selects the positive sign in \eqref{eq:return}.

\paragraph{The two endpoint singularities.}
Use the normalized height $\widehat d=d/C$ in \eqref{eq:XYheight}. Write $F_A(t,\widehat d)$ and $F_B(t,\widehat d)$ for the resulting polynomials $H_A(X,Y)$ and $H_B(X,Y)$. With $b_-=(10\sqrt5-29)/4<0$, the additional leading term checked by \code{jets.py} is
\[
 F_A(t,zt^2)=c_A t^4(z-1/4)(z-b_-)+O(t^5),\qquad c_A\ne0 .
\]
At the other end the preceding calculation gives
\[
 F_B(\tau-\varepsilon^2,b_2\varepsilon^4+z\varepsilon^5)
 =c_B\varepsilon^{10}(z^2-b_{5/2}^2)+O(\varepsilon^{11}),\qquad c_B\ne0 .
\]
Both are polynomial identities to the indicated orders in the small parameter, with $z$ indeterminate. The leading constants are nonzero in $\Q(\sqrt5)$.

Here is a common reduction. At departure take $x=t$, $v=\widehat d-(1/4+b_-)t^2/2$ and $m=4$. At return take $x=\tau-t$, $v=\widehat d-b_2x^2$ and $m=5$. After division by the corresponding $c_A$ or $c_B$, the equation in either case is $F(x,v)=0$, with
\[
 F(x,0)=-\beta_m^2x^m+O(x^{m+1}),\quad F_v(x,0)=O(x^{\lfloor m/2\rfloor+1}),
 \quad F_{vv}(0,0)=2,
\]
where $\beta_m=(1/4-b_-)/2$ or $b_{5/2}$, respectively. These statements follow by comparing the constant, linear and quadratic coefficients in $z$ after centering. Solve $F_v(x,v_0(x))=0$ analytically. Then $v_0=O(x^{\lfloor m/2\rfloor+1})$, so Taylor expansion gives
\[
 F(x,v)=(v-v_0(x))^2 U(x,v)-x^m V(x),\qquad U(0,0)=1,\quad V(0)=\beta_m^2.
\]
Thus $y=(v-v_0(x))\sqrt{U(x,v)/V(x)}$ is an analytic coordinate and $y^2=x^m$.

\begin{figure}[htbp]
\centering
\begin{tikzpicture}[x=1cm,y=1.15cm,font=\small,>=stealth,
  other/.style={color=otherbranch,line width=1pt,dash pattern=on 3.2pt off 2.15pt},
  upper/.style={line width=1.18pt,line cap=round}]
\definecolor{otherbranch}{HTML}{B3491B}
\definecolor{edgecolor}{HTML}{71859A}
\definecolor{polygonfill}{HTML}{EDF1F5}
\definecolor{capfill}{HTML}{D2EEEA}
\definecolor{ink}{HTML}{17374D}
\definecolor{acol}{HTML}{116E9B}
\definecolor{bcol}{HTML}{007D65}
\color{ink}
\node[anchor=west] at (-.58,4.45) {\bfseries (a) Departure at $\lambda_1$};
\node[anchor=west] at (7.22,4.45) {\bfseries (b) Return at $q_1$};
\begin{scope}[shift={(0,2.72)}]
\fill[polygonfill] (0,0) rectangle (5.6,-2.6);
\fill[capfill] plot coordinates {(0.00000,0.00000) (0.07000,0.00006) (0.14000,0.00023) (0.21000,0.00051) (0.28000,0.00090) (0.35000,0.00141) (0.42000,0.00203) (0.49000,0.00277) (0.56000,0.00361) (0.63000,0.00457) (0.70000,0.00564) (0.77000,0.00683) (0.84000,0.00812) (0.91000,0.00953) (0.98000,0.01105) (1.05000,0.01268) (1.12000,0.01443) (1.19000,0.01628) (1.26000,0.01825) (1.33000,0.02033) (1.40000,0.02252) (1.47000,0.02483) (1.54000,0.02724) (1.61000,0.02977) (1.68000,0.03241) (1.75000,0.03516) (1.82000,0.03802) (1.89000,0.04099) (1.96000,0.04407) (2.03000,0.04726) (2.10000,0.05057) (2.17000,0.05399) (2.24000,0.05751) (2.31000,0.06115) (2.38000,0.06490) (2.45000,0.06876) (2.52000,0.07273) (2.59000,0.07681) (2.66000,0.08100) (2.73000,0.08530) (2.80000,0.08971) (2.87000,0.09423) (2.94000,0.09886) (3.01000,0.10360) (3.08000,0.10845) (3.15000,0.11341) (3.22000,0.11848) (3.29000,0.12366) (3.36000,0.12895) (3.43000,0.13435) (3.50000,0.13986) (3.57000,0.14547) (3.64000,0.15120) (3.71000,0.15703) (3.78000,0.16298) (3.85000,0.16903) (3.92000,0.17519) (3.99000,0.18147) (4.06000,0.18785) (4.13000,0.19433) (4.20000,0.20093) (4.27000,0.20763) (4.34000,0.21445) (4.41000,0.22137) (4.48000,0.22840) (4.55000,0.23554) (4.62000,0.24278) (4.69000,0.25013) (4.76000,0.25760) (4.83000,0.26516) (4.90000,0.27284) (4.97000,0.28062) (5.04000,0.28851) (5.11000,0.29651) (5.18000,0.30462) (5.25000,0.31283) (5.32000,0.32115) (5.39000,0.32957) (5.46000,0.33811) (5.53000,0.34675) (5.60000,0.35549)} -- (5.6,0) -- cycle;
\foreach \y in {-2,-1,0}{
  \draw[white,thick] (0,\y)--(5.6,\y);
  \node[left,font=\footnotesize] at (0,\y) {$\y$};}
\draw[edgecolor,->] (0,-2.6)--(0,1.10) node[above right,ink] {$10^4d$};
\draw[edgecolor] (0,0)--(5.6,0);
\draw[upper,acol] plot coordinates {(0.00000,0.00000) (0.07000,0.00006) (0.14000,0.00023) (0.21000,0.00051) (0.28000,0.00090) (0.35000,0.00141) (0.42000,0.00203) (0.49000,0.00277) (0.56000,0.00361) (0.63000,0.00457) (0.70000,0.00564) (0.77000,0.00683) (0.84000,0.00812) (0.91000,0.00953) (0.98000,0.01105) (1.05000,0.01268) (1.12000,0.01443) (1.19000,0.01628) (1.26000,0.01825) (1.33000,0.02033) (1.40000,0.02252) (1.47000,0.02483) (1.54000,0.02724) (1.61000,0.02977) (1.68000,0.03241) (1.75000,0.03516) (1.82000,0.03802) (1.89000,0.04099) (1.96000,0.04407) (2.03000,0.04726) (2.10000,0.05057) (2.17000,0.05399) (2.24000,0.05751) (2.31000,0.06115) (2.38000,0.06490) (2.45000,0.06876) (2.52000,0.07273) (2.59000,0.07681) (2.66000,0.08100) (2.73000,0.08530) (2.80000,0.08971) (2.87000,0.09423) (2.94000,0.09886) (3.01000,0.10360) (3.08000,0.10845) (3.15000,0.11341) (3.22000,0.11848) (3.29000,0.12366) (3.36000,0.12895) (3.43000,0.13435) (3.50000,0.13986) (3.57000,0.14547) (3.64000,0.15120) (3.71000,0.15703) (3.78000,0.16298) (3.85000,0.16903) (3.92000,0.17519) (3.99000,0.18147) (4.06000,0.18785) (4.13000,0.19433) (4.20000,0.20093) (4.27000,0.20763) (4.34000,0.21445) (4.41000,0.22137) (4.48000,0.22840) (4.55000,0.23554) (4.62000,0.24278) (4.69000,0.25013) (4.76000,0.25760) (4.83000,0.26516) (4.90000,0.27284) (4.97000,0.28062) (5.04000,0.28851) (5.11000,0.29651) (5.18000,0.30462) (5.25000,0.31283) (5.32000,0.32115) (5.39000,0.32957) (5.46000,0.33811) (5.53000,0.34675) (5.60000,0.35549)};
\draw[other] plot coordinates {(0.00000,0.00000) (0.07000,-0.00038) (0.14000,-0.00150) (0.21000,-0.00338) (0.28000,-0.00600) (0.35000,-0.00938) (0.42000,-0.01351) (0.49000,-0.01838) (0.56000,-0.02401) (0.63000,-0.03039) (0.70000,-0.03751) (0.77000,-0.04539) (0.84000,-0.05401) (0.91000,-0.06338) (0.98000,-0.07350) (1.05000,-0.08438) (1.12000,-0.09600) (1.19000,-0.10836) (1.26000,-0.12148) (1.33000,-0.13535) (1.40000,-0.14996) (1.47000,-0.16532) (1.54000,-0.18144) (1.61000,-0.19829) (1.68000,-0.21590) (1.75000,-0.23426) (1.82000,-0.25336) (1.89000,-0.27321) (1.96000,-0.29381) (2.03000,-0.31516) (2.10000,-0.33725) (2.17000,-0.36009) (2.24000,-0.38368) (2.31000,-0.40802) (2.38000,-0.43310) (2.45000,-0.45893) (2.52000,-0.48551) (2.59000,-0.51283) (2.66000,-0.54091) (2.73000,-0.56973) (2.80000,-0.59929) (2.87000,-0.62961) (2.94000,-0.66067) (3.01000,-0.69247) (3.08000,-0.72503) (3.15000,-0.75833) (3.22000,-0.79238) (3.29000,-0.82717) (3.36000,-0.86271) (3.43000,-0.89900) (3.50000,-0.93603) (3.57000,-0.97381) (3.64000,-1.01234) (3.71000,-1.05162) (3.78000,-1.09164) (3.85000,-1.13240) (3.92000,-1.17392) (3.99000,-1.21618) (4.06000,-1.25919) (4.13000,-1.30294) (4.20000,-1.34744) (4.27000,-1.39269) (4.34000,-1.43868) (4.41000,-1.48542) (4.48000,-1.53291) (4.55000,-1.58114) (4.62000,-1.63012) (4.69000,-1.67984) (4.76000,-1.73032) (4.83000,-1.78154) (4.90000,-1.83350) (4.97000,-1.88621) (5.04000,-1.93967) (5.11000,-1.99388) (5.18000,-2.04883) (5.25000,-2.10453) (5.32000,-2.16098) (5.39000,-2.21817) (5.46000,-2.27611) (5.53000,-2.33480) (5.60000,-2.39423)};
\fill (0,0) circle (1.7pt) node[above right=1.5pt] {$\lambda_1$};
\node[acol] at (4.62,.46) {$A$};
\node at (1.68,-1.56) {$S_5$};
\draw[edgecolor,->] (0,-2.6)--(6.17,-2.6) node[right] {$t$};
\foreach \x/\v in {0/0,2.8/0.01,5.6/0.02}{
 \draw[edgecolor] (\x,-2.6)--++(0,-.06) node[below,ink,font=\footnotesize] {$\v$};}
\end{scope}
\begin{scope}[shift={(7.8,.58)}]
\fill[polygonfill] (0,-.46) rectangle (6.36,0);
\fill[capfill] plot coordinates {(5.60000,0.00000) (5.53000,0.00040) (5.46000,0.00163) (5.39000,0.00370) (5.32000,0.00662) (5.25000,0.01040) (5.18000,0.01506) (5.11000,0.02059) (5.04000,0.02700) (4.97000,0.03431) (4.90000,0.04252) (4.83000,0.05162) (4.76000,0.06164) (4.69000,0.07257) (4.62000,0.08442) (4.55000,0.09720) (4.48000,0.11090) (4.41000,0.12553) (4.34000,0.14110) (4.27000,0.15761) (4.20000,0.17506) (4.13000,0.19346) (4.06000,0.21281) (3.99000,0.23311) (3.92000,0.25438) (3.85000,0.27660) (3.78000,0.29978) (3.71000,0.32393) (3.64000,0.34906) (3.57000,0.37515) (3.50000,0.40222) (3.43000,0.43026) (3.36000,0.45929) (3.29000,0.48930) (3.22000,0.52029) (3.15000,0.55227) (3.08000,0.58524) (3.01000,0.61920) (2.94000,0.65416) (2.87000,0.69011) (2.80000,0.72706) (2.73000,0.76501) (2.66000,0.80396) (2.59000,0.84392) (2.52000,0.88488) (2.45000,0.92685) (2.38000,0.96983) (2.31000,1.01382) (2.24000,1.05882) (2.17000,1.10484) (2.10000,1.15187) (2.03000,1.19992) (1.96000,1.24899) (1.89000,1.29908) (1.82000,1.35019) (1.75000,1.40233) (1.68000,1.45549) (1.61000,1.50967) (1.54000,1.56488) (1.47000,1.62112) (1.40000,1.67839) (1.33000,1.73670) (1.26000,1.79603) (1.19000,1.85639) (1.12000,1.91780) (1.05000,1.98023) (0.98000,2.04370) (0.91000,2.10821) (0.84000,2.17376) (0.77000,2.24035) (0.70000,2.30797) (0.63000,2.37664) (0.56000,2.44635) (0.49000,2.51710) (0.42000,2.58890) (0.35000,2.66174) (0.28000,2.73562) (0.21000,2.81055) (0.14000,2.88653) (0.07000,2.96355) (-0.00000,3.04162)} -- (0,0) -- cycle;
\foreach \y in {0,1,2,3}{
  \draw[edgecolor!21] (0,\y)--(6.36,\y);
  \node[left,font=\footnotesize] at (0,\y) {$\y$};}
\draw[edgecolor,->] (0,-.46)--(0,3.24) node[above right,ink] {$10^4d$};
\draw[edgecolor] (0,0)--(6.36,0);
\draw[upper,bcol] plot coordinates {(5.60000,0.00000) (5.53000,0.00040) (5.46000,0.00163) (5.39000,0.00370) (5.32000,0.00662) (5.25000,0.01040) (5.18000,0.01506) (5.11000,0.02059) (5.04000,0.02700) (4.97000,0.03431) (4.90000,0.04252) (4.83000,0.05162) (4.76000,0.06164) (4.69000,0.07257) (4.62000,0.08442) (4.55000,0.09720) (4.48000,0.11090) (4.41000,0.12553) (4.34000,0.14110) (4.27000,0.15761) (4.20000,0.17506) (4.13000,0.19346) (4.06000,0.21281) (3.99000,0.23311) (3.92000,0.25438) (3.85000,0.27660) (3.78000,0.29978) (3.71000,0.32393) (3.64000,0.34906) (3.57000,0.37515) (3.50000,0.40222) (3.43000,0.43026) (3.36000,0.45929) (3.29000,0.48930) (3.22000,0.52029) (3.15000,0.55227) (3.08000,0.58524) (3.01000,0.61920) (2.94000,0.65416) (2.87000,0.69011) (2.80000,0.72706) (2.73000,0.76501) (2.66000,0.80396) (2.59000,0.84392) (2.52000,0.88488) (2.45000,0.92685) (2.38000,0.96983) (2.31000,1.01382) (2.24000,1.05882) (2.17000,1.10484) (2.10000,1.15187) (2.03000,1.19992) (1.96000,1.24899) (1.89000,1.29908) (1.82000,1.35019) (1.75000,1.40233) (1.68000,1.45549) (1.61000,1.50967) (1.54000,1.56488) (1.47000,1.62112) (1.40000,1.67839) (1.33000,1.73670) (1.26000,1.79603) (1.19000,1.85639) (1.12000,1.91780) (1.05000,1.98023) (0.98000,2.04370) (0.91000,2.10821) (0.84000,2.17376) (0.77000,2.24035) (0.70000,2.30797) (0.63000,2.37664) (0.56000,2.44635) (0.49000,2.51710) (0.42000,2.58890) (0.35000,2.66174) (0.28000,2.73562) (0.21000,2.81055) (0.14000,2.88653) (0.07000,2.96355) (-0.00000,3.04162)};
\draw[other] plot coordinates {(5.60000,0.00000) (5.53000,0.00038) (5.46000,0.00152) (5.39000,0.00340) (5.32000,0.00600) (5.25000,0.00931) (5.18000,0.01334) (5.11000,0.01807) (5.04000,0.02349) (4.97000,0.02959) (4.90000,0.03639) (4.83000,0.04385) (4.76000,0.05200) (4.69000,0.06080) (4.62000,0.07027) (4.55000,0.08040) (4.48000,0.09119) (4.41000,0.10262) (4.34000,0.11470) (4.27000,0.12742) (4.20000,0.14078) (4.13000,0.15478) (4.06000,0.16941) (3.99000,0.18467) (3.92000,0.20055) (3.85000,0.21706) (3.78000,0.23419) (3.71000,0.25193) (3.64000,0.27029) (3.57000,0.28926) (3.50000,0.30884) (3.43000,0.32903) (3.36000,0.34982) (3.29000,0.37121) (3.22000,0.39320) (3.15000,0.41579) (3.08000,0.43897) (3.01000,0.46274) (2.94000,0.48710) (2.87000,0.51205) (2.80000,0.53759) (2.73000,0.56370) (2.66000,0.59040) (2.59000,0.61768) (2.52000,0.64554) (2.45000,0.67397) (2.38000,0.70297) (2.31000,0.73255) (2.24000,0.76270) (2.17000,0.79341) (2.10000,0.82469) (2.03000,0.85653) (1.96000,0.88894) (1.89000,0.92191) (1.82000,0.95543) (1.75000,0.98952) (1.68000,1.02416) (1.61000,1.05935) (1.54000,1.09510) (1.47000,1.13140) (1.40000,1.16825) (1.33000,1.20564) (1.26000,1.24359) (1.19000,1.28208) (1.12000,1.32111) (1.05000,1.36068) (0.98000,1.40080) (0.91000,1.44145) (0.84000,1.48265) (0.77000,1.52438) (0.70000,1.56665) (0.63000,1.60945) (0.56000,1.65278) (0.49000,1.69665) (0.42000,1.74105) (0.35000,1.78597) (0.28000,1.83143) (0.21000,1.87741) (0.14000,1.92391) (0.07000,1.97094) (-0.00000,2.01850)};
\draw[upper,ink] (5.6,0)--(6.36,0) node[midway,above] {$E$};
\fill (5.6,0) circle (1.7pt) node[above left=1.7pt] {$q_1$};
\node[bcol] at (1.05,2.47) {$B$};
\node at (2.55,-.23) {$S_5$};
\draw[edgecolor,->] (0,-.46)--(6.58,-.46);
\foreach \x/\v in {0/-0.02,2.8/-0.01,5.6/0}{
 \draw[edgecolor] (\x,-.46)--++(0,-.06) node[below,ink,font=\footnotesize] {$\v$};}
\node[anchor=west,font=\footnotesize] at (6.06,-.71) {$t-\tau$};
\end{scope}
\begin{scope}[shift={(1.25,-.66)},font=\footnotesize]
\draw[upper,ink] (0,0)--(.7,0) node[right] {boundary of $\Lambda_5$};
\draw[other] (4.05,0)--(4.75,0) node[right,ink] {other branch};
\fill[capfill] (8.0,-.105) rectangle (8.65,.105);
\node[right] at (8.72,0) {cap outside $S_5$};
\end{scope}
\end{tikzpicture}
\caption{Branch selection at the two ends of the cap. At $\lambda_1$ the dashed branch enters $S_5$. At $q_1$ the dashed half-branch lies outside $S_5$ but inside $\Lambda_5$. Both panels use the same scales. The thin horizontal line is the polygon edge. The plots use numerical solutions of the implicit equations.}
\label{fig:endbranches}
\end{figure}
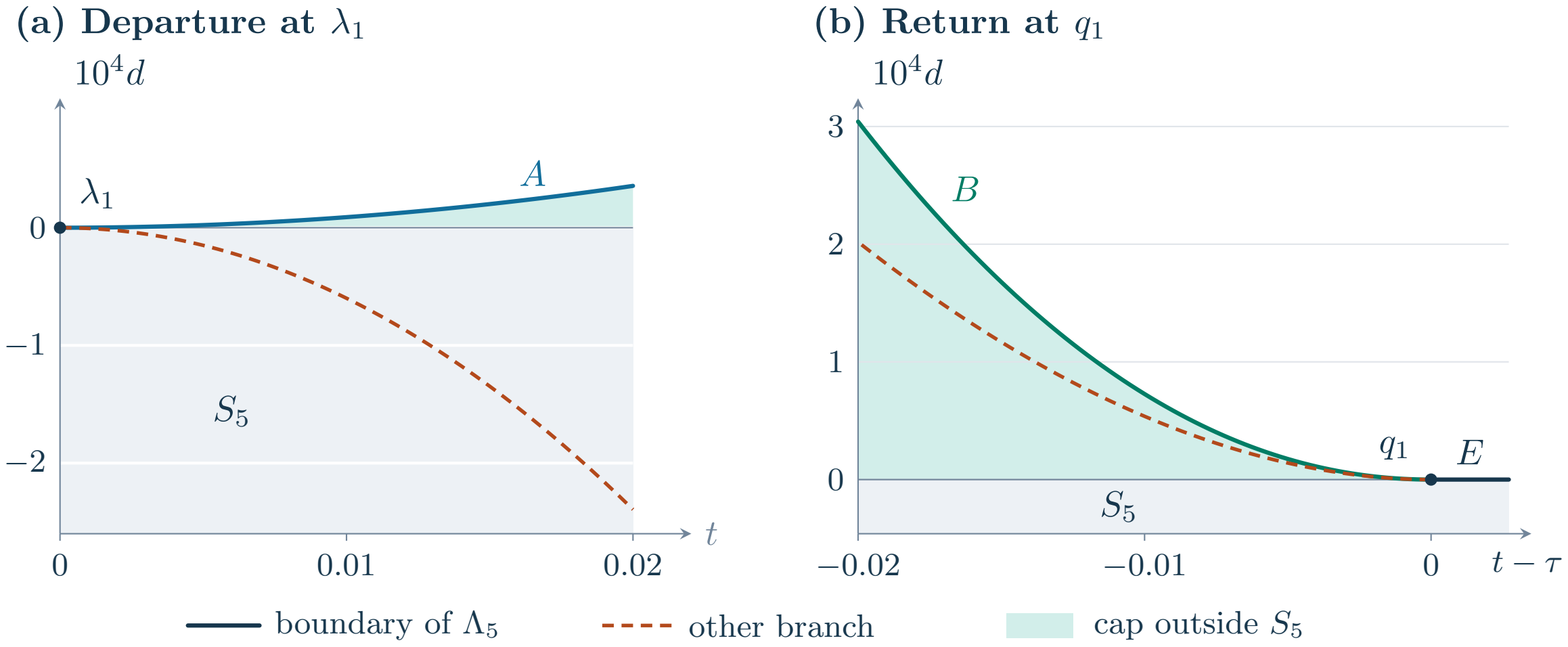

At $\lambda_1$ the two smooth branches have quadratic contact (a tacnode). For $t>0$ small, the second branch has $\widehat d=b_-t^2+O(t^3)$ and lies inside the polygon. At $q_1$ the two stationary half-branches constitute a single cusp, with no real continuation to $t>\tau$ near $q_1$. The singularities belong to the algebraic curves. At either end the cap boundary follows just one half-branch, as illustrated in Figure~\ref{fig:endbranches}. This completes the proof of Theorem~\ref{th:geom}. \hfill$\square$

\paragraph{Relative chord weights.}
The order in which the chords grow can be compared with the geometric height of the cap. In particular, the greatest relative advantage of the middle chord over the two adjacent chords occurs before the greatest distance from the polygon.
The single weight $s$ and the combined weight $2a$ agree to first
order at $\lambda_1$. The ratio $\omega=s/(2a)$ has right limit one
there. We locate its maximum on $A$.
Indeed, writing primes for differentiation in $s$ on $A$, we have
\[
 2a^2 \omega'=\mathcal W,\qquad \mathcal W=a-sa',\qquad \mathcal W'=-sa'' .
\]
The path check in \code{weights.py} gives $a''<0$ for $0\le s\le1/16$,
$\mathcal W(1)<0$, and $a''>0$ on every subsequent interval permitting a zero
of $\mathcal W$. Since $\mathcal W(0)=0$, precisely one interior zero occurs. It satisfies
$0.2294047<t<0.2294048$ and $1.0623940<\omega<1.0623942$.
On $T_1$ the ratio falls through one at $a=1/2$,
$0.3349016<t<0.3349017$. On $T_2$ the same check gives
$0<\dd a/\dd b<a/b$ for $b>0$. On $B$, with derivatives now
taken in $h$, it gives $s'>2a'>0$, $b'<0$ and $s'a-sa'>0$.
Thus, in the direction of traversal, $\omega$ continues to fall to $1/2$
and $b/a$ rises from zero at the start of $T_2$ to one at $q_1$.
Both ratios then stay constant on $E$.

\section{Further questions}
Two features of order five merit separate study in larger orders. The phase comparison selects the realizing weights on the returning arc, and rigidity at the single point $q_1$ starts continuation along the curved part. Even on a fixed chord face, several Fourier modes may compete. The second-order threshold in \cite[Theorem~7]{edges} describes a local change of stability of the circulant. When does it also locate the global return to the polygon? The sign criterion proposed in \cite[Conjecture~8.2]{note} suggests one approach.

Rigidity at the threshold already fails in order six. At $t=1/3$ on the edge from $\lambda_1$ to $\lambda_2$ of $S_6$, the second author exhibited a four-chord realization with weights $(1,2,2,1,0,0)/\sqrt6$ \cite[Proposition~5.2]{note}. It belongs to a two-parameter family containing the circulant. Indeed, put $\zeta=e^{-\pi\iu/3}$ and take a unit six-cycle with step-two weights
\[
 w_j=h+2\re(\eta\zeta^j),\qquad h=\sqrt{1/9+|\eta|^2},\qquad
 \eta\in\C,\quad 0\le w_j\le1 .
\]
All sufficiently small $\eta$ are admissible. Taking $\eta=\iu s/\sqrt3$ for $0\le s\le1/\sqrt6$ gives the path $(h,h+s,h+s,h,h-s,h-s)$ between the two realizations.

To verify this, let $Q_6$ be the cyclic shift $(Q_6v)_j=v_{j+1}$ and $f_k=(\zeta^{jk})_{j=0}^5$. For $6L=I-Q_6+\diag(w)(I-Q_6^2)$ the span of $f_0,f_1,f_2,f_3$ is invariant, as is the span of $f_0,f_3$. On the quotient of the former by the latter, $z_*I-6L$ at $z_*=1+2\iu/\sqrt3$ has matrix
\[
 \begin{pmatrix}1/3-h&-\bar\eta\\-\eta&-1/3-h\end{pmatrix}
 \diag(1-\zeta^2,1-\zeta^4)
\]
in the basis induced by $f_1,f_2$. Its determinant vanishes. Thus all these matrices realize $z_*/6$ at the threshold. Does this point lie on $\partial\Lambda_6$? Does the family exhaust its realizations up to relabeling? Can continuation start from a family of realizations even when no single one is isolated?

A further question concerns the proof for order five. On the returning arc the variance constraint \eqref{eq:variance} and the two phase losses suffice to treat the entire chord face. Can an inequality in the original row weights force every competing realization of rank at most one onto such a face, or give an increasing variation as in \eqref{eq:rise}? Such an inequality would remove the largest enumeration in the present argument.

\appendix
\section{Validation of the numerical inequalities}\label{sec:intervals}
This appendix specifies how interval statements and face counts in the proof can be reproduced. The two face runs use the same algorithms with different grids and subdivisions. No decision is made by rounding an approximate eigenvalue to the nearest point of a proposed curve.

\subsection{Parametric contraction}
The programs for $A,T_2,B$ use $x=\re u$ and $v=0.32492x-1.05146-\im u$ with exact decimal constants. The four unknowns are $(x,v,a,\varkappa)$, $(x,v,a,\ell)$ and $(x,v,M,q)$, respectively. Write $f(z,\xi)=0$ for the four real equations, with $\xi=s,b,h$ on $A,T_2,B$, respectively. For an interval $\mathcal I$ with midpoint $\xi_c$, floating-point Newton iteration proposes a center $z_c$ and an approximate inverse Jacobian $\mathsf J$. Their rounded dyadic values are then treated as exact. On a box $\mathcal X$ of radius $c|\mathcal I|+8192\delta_0$ about $z_c$, with $c=2,5,4$ respectively, compute
\[
 \mathsf T=I_4-\mathsf J f_z(\mathcal X,\mathcal I),\qquad \mathbf b=-\mathsf J f_\xi(\mathcal X,\mathcal I),\qquad
 \mathbf a=z_c-\mathsf J f(z_c,\xi_c).
\]
Automatic differentiation and outward rounding give the tests
\[
 \|\mathsf T\|_\infty<3/4,\quad\|\mathbf b\|_\infty\le24,\qquad
 \mathbf a+\mathbf b(\mathcal I-\xi_c)+\mathsf T(\mathcal X-z_c)\subset\operatorname{int}\mathcal X .
\]
Thus $z\mapsto z-\mathsf J f(z,\xi)$ is a contraction of $\mathcal X$ into itself for every $\xi\in \mathcal I$. Both $\mathsf J$ and $f_z$ are invertible. The tests include the preceding endpoint enclosure in the next box. At the first interval of $A,B$ the exact initial data are enclosed. On $T_2$ the left endpoint is separately enclosed in the initial box and identified by the cubic. The derivative enclosure $z'\in \mathbf b+\mathsf T z'$ gives a norm bound of 96. The iteration starts with the slightly larger bound 100. For the inflection test on $A$, solve the twice differentiated equation with the same matrix and a new right-hand side. The primary path covers have 2066 intervals for $A$, 625 for the extension of $T_2$ and 1054 for the extension of $B$. A further pass on $A$ refines possible zeros relevant to the geometry down to length $2^{-28}$.

For $T_1$, evaluate \eqref{eq:cubic} on intervals of length $2^{-15}$, refined at potential zeros of $\ell,\nu$ to length $2^{-34}$. The roots of the two univariate polynomials are isolated using endpoint signs and derivative bounds. The primary cover retains 856 intervals. In the arc programs the basic interval mesh is $\delta_0=2^{-42}$, or $2^{-43}$ in the replay. Bounds on radicals are verified by squaring. Products for outward rounding use signed 128-bit intermediates.

\subsection{The spectral rectangles for the four arcs}
Use a grid of step $\epsilon_u=2^{-34}$ for $(x,v)$ and coefficient step $\delta_c=2^{-39}$, except that on $B$ these steps are $2^{-28}$ and $2^{-38}$. The replay halves $\delta_c$. Enclose consecutive intervals of the path by coordinate rectangles and enlarge the truncated radii by $3\epsilon_u$. For center $u_c$ and radii $d_x,d_v$ the tests give
\[
 |\re u|<0.39,\quad|\im u|<1.18,\quad |u|,|u_c|<1.25,\quad
 |u-u_c|\le r=2d_x+d_v+8\epsilon_u<1/16.
\]
For $P=u^4+\sum_{i=0}^3\mathsf p_i u^i$ each stored coefficient has error at most $90\delta_c$ since at most 18 bisections occur per weight. Horner evaluation of $P_c=P(u_c)$ and $P_{u,c}=P_u(u_c)$ costs less than $1000\delta_c$ in each. Bounds in units of $\delta_c$ are $92\sum_{j=0}^3 1.25^j$ and $92(1+2\cdot1.25+3\cdot1.25^2)+2\sum_{j=0}^3 1.25^j$, allowing two units per truncated complex product.
Use the segment with endpoints $P_c\pm(1+0.32492\iu)P_{u,c}d_x$ and coordinate errors
\[
 (d_v+4\epsilon_u)(|\re P_{u,c}|+|\im P_{u,c}|)
 +r^2\bigl(|\mathsf p_2|+4|\mathsf p_3|+10+r(|\mathsf p_3|+7)\bigr)+4096\delta_c .
\]
This is Taylor's bound with $6|u_c|^2<10$, $4|u_c|<6$, including truncations. For edge differences the leading terms cancel. Add to the difference of the center values the coordinate errors
\[
 8192\delta_c+r(|\Delta \mathsf p_1|+3|\Delta \mathsf p_2|+5|\Delta \mathsf p_3|).
\]
These follow from $2|u|<3$, $3|u|^2<5$. Binary coefficients have magnitude at most 32000 by direct checks. Values and derivatives have magnitudes below 300000. Scaled coordinates and differences with error bounds fit below $2^{60}$ in magnitude.

Several intermediate shifts in \code{eval} round down. We detail the allowances for these operations. In units of $\delta_c$, upper bounds $\alpha_j,\beta_j$ for the absolute errors in the value and derivative accumulators, respectively, satisfy
\[
 \alpha_0=\beta_0=0,\qquad \alpha_{j+1}=\tfrac54\alpha_j+92,\qquad
 \beta_{j+1}=\tfrac54\beta_j+\alpha_j+2 .
\]
Thus $\alpha_4<531$ and $\beta_4<766$. The derivative error contributes at most $2r\beta_4$ to the linear terms including the vertical error. The coefficient errors in the remainder contribute at most $(450+90r)r^2$. The shifts of the two components of $P_{u,c}d_x$ and subsequent products by the fixed ratio cost less than four units per coordinate. The three nested shifts in the radius cost at most $1+r+r^2$ units. Even allowing ten units for these truncations, the total is bounded by
\[
 531+2r\cdot766+(450+90r)r^2+10<650<4096 .
\]
For an edge difference the bound is $2\cdot531+180(1+3+5)r+1<1200<8192$. Both estimates use $r<1/16$ and the actual stored center, whose vertical truncation is covered by the $4\epsilon_u$ allowance.

\subsection{Bernstein cover for the straight segment}
Here use $\xi=(t-\tau)/(1-\tau)$. For $u(t)=\mu-tg$, the degree-four Bernstein coefficient of index $k$ in $\xi$ of $12u^j$ is
\[
 \frac{12}{\binom4j}\,e_j(\underbrace{u(1),\ldots,u(1)}_{k},
                   \underbrace{u(\tau),\ldots,u(\tau)}_{4-k}) .
\]
The coefficients of $12P$ thus have the form $(n_0+n_1\tau)+(n_2+n_3\tau)\mu$ with integers $n_0,n_1,n_2,n_3$ by $\mu^2=(1-\tau)\mu-1$, $\tau^2=3\tau-1$. Use the real basis $1,\mu$. For $S_{\rm sc}=10^{12}$, or $10^{13}$ in the replay, the floor of $S_{\rm sc}\tau$ is certified by its quadratic. The code verifies $|n_1|,|n_3|<10^5$ at each initial coefficient. After $j$ subdivisions the scaled coordinate error is at most $10^5+4j$, since a weight split takes one average and a parameter split takes four levels of de Casteljau averaging. Stored coordinates are checked against $3\cdot10^{18}$. Both runs reach maximum depth 61.

\subsection{Separation and reproducibility}
For either representation, with a common coordinate error bound $\varepsilon$, first try coordinate separation with margin $\varepsilon$. Otherwise seek a functional $(\pm1,\theta)$ or $(\theta,\pm1)$ with $|\theta|\le1$ exceeding $2\varepsilon$ at all stored points. This is a one-variable system of strict inequalities, decided by exact cross multiplication. It proves exclusion over the entire convex hull. Failure to separate triggers the other tests of Section~\ref{sec:global} or subdivision. Reaching the depth limit with no proof is a failed verification.

The script \code{vertices.py} checks the common coefficient calculation at all $2^{20}$ binary vertices by expanding the order-five determinant directly over permutations at $u=-1,0,2,3$. After division by $u-1$ the two monic quartics differ by a polynomial of degree at most three. Agreement at these four arguments suffices. The maxima of $|\mathsf p_3|,|\mathsf p_2|,|\mathsf p_1|,|\mathsf p_0|$ are $16,96,256,256$. As a separate check of the orbit counts, the fixed-point sums in Burnside's lemma give $1560/120=13$ for the maps and $240/10=24$ for the remaining chord words.

\paragraph{Running the supplement.}
The companion archive \code{lambda5C-supplement.zip} includes a notation guide in \code{NOTATION.md}. The samples for Figure~\ref{fig:endbranches} and the script that computes them are in \code{demo/}. In its \code{checks} directory run \code{python verify.py --faces-only} for the computational steps of Theorem~\ref{th:main}. This mode uses standard Python and GCC. It includes the exact contraction at the third join, as well as the separate vertex and smooth-point checks. To include all calculations for Theorem~\ref{th:geom}, install the versions listed in \code{requirements.txt} and run \code{python verify.py}. The table lists the main dependencies.
\begin{center}\small
\begin{tabular}{@{}ll@{}}
\toprule
Claim & Checks in the supplement\\
\midrule
Path, isolation and cover & Five programs in Table~\ref{tab:cover}, local identities, \code{tube.py}\\
Third join in \eqref{eq:join} & \code{bounds.hpp}, \code{join\_rational.py}\\
Factor selection & \code{junction.py}, \code{curves.py}\\
Absolute irreducibility & \code{irreducible.py}\\
Convexity on $B$ and jumps & \code{convexB}, \code{t1.cpp}, \code{t2.cpp}, \code{curvature.py}\\
Peak and endpoint expansions & \code{peak.py}, \code{exit\_series.py}, \code{fourier.py}, \code{jets.py}\\
Endpoint singularities and weight ratios & \code{jets.py}, \code{weights.py}\\
\bottomrule
\end{tabular}
\end{center}

The option \code{--both} runs the face programs on both grids. Adding \code{--shifted} to the full run repeats the interpolation on $-271,\ldots,275$ in both coordinates. The face runs share the same algorithms. The quotient is also tested at three points outside each interpolation grid. GCC must support C++17, arithmetic right shift and signed 128-bit integers. Assertions must be enabled. The routines in \code{bounds.hpp} compare fixed-point endpoints with rational bounds by integer cross multiplication. No test reads a precomputed log or a figure. The offline visualization \code{demo/explore.html} displays numerical samples for orientation.

\clearpage
\section*{Author contributions and use of generative AI}\label{sec:disclosure}
Pavel Chebotarev led the investigation. Building on his earlier work on the
polygon conjecture, he formulated the questions for order five, assembled
the starting materials, chose the sequence of problems to address, formulated 
hypotheses to be tested, and proposed interpreting the evolution of the realizing 
digraphs as competition between chord weights.

Hariprasad Manjunath developed the general framework in \cite{note},
including the switching law, the reduction to one fractional entry per row
and the computer-assisted enclosure for order five. He set the broader
scope of that investigation and explored related problems to overcome
obstacles in developing the proofs. He also reviewed the present manuscript,
identified the degree-seven factor that determines the right endpoint of $T_1$,
and suggested clarifications to the convexity statement and the leading-order
maximization near $\lambda_1$.

Both authors used generative AI extensively to develop detailed proofs
and computational checks. In the work on order five, OpenAI Codex proposed
key mathematical ideas, developed substantial parts of the proofs, wrote
the verification programs, generated the figures and interactive
demonstration, and drafted much of the manuscript. We also used ChatGPT to
look for gaps in the arguments and to revise the exposition.

The computational steps of the proofs can be checked using the programs
in the supplement without access to a generative model. Appendix~\ref{sec:intervals}
describes the scope of these checks. We take responsibility for the mathematical
claims, the software, the references, and the presentation.

\section*{Acknowledgments}
The first author thanks Rafig Agaev for their long-standing collaboration.

\end{document}